\documentclass[11pt]{amsart}

\usepackage[utf8]{inputenc}
\usepackage[T1]{fontenc}
\usepackage{lmodern}
\usepackage{amsmath,amssymb,amsthm,mathtools}
\usepackage[margin=1in]{geometry}
\usepackage{booktabs}
\usepackage{array}
\usepackage{enumitem}
\usepackage{xcolor}
\usepackage[colorlinks=true,linkcolor=blue!50!black,citecolor=blue!50!black,urlcolor=blue!50!black]{hyperref}

\newtheorem{theorem}{Theorem}[section]
\newtheorem{proposition}[theorem]{Proposition}
\newtheorem{lemma}[theorem]{Lemma}
\theoremstyle{definition}
\newtheorem{definition}[theorem]{Definition}
\newtheorem{example}[theorem]{Example}
\theoremstyle{remark}
\newtheorem{remark}[theorem]{Remark}

\newcommand{\C}{\mathbb{C}}
\newcommand{\R}{\mathbb{R}}
\newcommand{\Z}{\mathbb{Z}}

\newcommand{\eps}{\varepsilon}
\newcommand{\Le}{L_{\varepsilon}}
\newcommand{\Vol}{\operatorname{Vol}}
\newcommand{\lct}{\operatorname{lct}}
\newcommand{\ord}{\operatorname{ord}}
\newcommand{\Jac}{\operatorname{Jac}_{\mathbb{C}}}
\newcommand{\cG}{\mathcal{G}}
\newcommand{\cT}{\mathcal{T}}
\newcommand{\Rreg}{R_{\varepsilon}}
\providecommand{\doi}[1]{\href{https://doi.org/#1}{doi:\nolinkurl{#1}}}
\providecommand{\arxivlink}[1]{\href{https://arxiv.org/abs/#1}{arXiv:#1}}
\hypersetup{pdftitle={Volume Asymptotics of Plane Curve Singularities},
  pdfauthor={Juliana Roberta Theodoro de Lima and Nivaldo Grulha}}

\begin{document}

\title{Volume Asymptotics of Plane Curve Singularities}

\author{Juliana Roberta Theodoro de Lima}
\address{Instituto de Matem\'atica, Universidade Federal de Alagoas, Av.\ Lourival Melo Mota, Macei\'o, AL, 57072-970, Brazil}
\email{juliana.lima@im.ufal.br}

\author{Nivaldo Grulha}
\address{Instituto de Ci\^encias Matem\'aticas e de Computa\c{c}\~ao, Universidade de S\~ao Paulo, Av.\ Trabalhador S\~ao-Carlense 400, S\~ao Carlos, SP, 13566-590, Brazil}
\email{njunior@icmc.usp.br}

\thanks{Both authors contributed equally to this work.}

\subjclass[2020]{32S45, 32S55, 14E15, 32S25, 58K10, 11S80}
\keywords{Plane curve singularities, embedded resolution of singularities, monodromy zeta function, sublevel-set volume asymptotics, log canonical threshold, A'Campo's formula, Bernstein--Sato polynomial, Newton polygon}

\begin{abstract}
Let $f$ be a reduced plane curve germ. We study the volume $V(\eps)$ of the
region where $|f|<\eps$, near the singular point, as $\eps\to0$. It has an
asymptotic expansion in powers of $\eps$ and $\log\eps$. A resolution of the
singularity gives the possible exponents, and the monodromy rules some of
them out, but neither tells which exponents actually occur: this is decided
by the coefficients. For a Newton non-degenerate germ we compute, under a
non-resonance condition, the coefficient attached to an edge of the Newton
polygon that carries exactly two monomials: it is an explicit product of
Gamma values read off the polygon. An analogous formula holds for the first
shifted candidate when the next weighted level carries a single monomial.
The coefficient vanishes exactly under an explicit arithmetic condition on
the polygon, which can hold at exponents allowed by the monodromy, and it
can be negative. The coefficients of the logarithmic terms are sums
of squares, so they are never negative, but they depend on the coordinates:
$xy$ and $xy(1+cxy)$ define equivalent singularities with different volume
expansions. Finally, for a singular germ other than an ordinary double
point, the leading term carries a logarithm exactly when at least two
components of the minimal resolution compute the log canonical threshold,
and then the monodromy has a Jordan block of size two.
\end{abstract}

\maketitle

\section{Introduction}
\label{sec:intro}

Let $f\colon(\C^2,0)\to(\C,0)$ be a reduced holomorphic germ. For a
relatively compact neighbourhood $B$ of the origin with smooth boundary
transverse to $f^{-1}(0)$, set
\[
V_B(\eps)=\Vol\bigl(B\cap\{|f|<\eps\}\bigr).
\]
The existence of power-log expansions of such volumes and the meromorphic
continuation of the complex power $\int_B|f|^{2s}\,d\Vol$, two closely
related facts, are classical~\cite{Bernstein1972,Jeanquartier1970,Igusa1974,Barlet1982,Varchenko1976,AGZV2,Igusa2000}.
The possible exponents, the \emph{candidates}, are read off an embedded
resolution, and the smallest one is twice the log canonical
threshold~\cite[Prop.~8.5]{Kollar1997}. This paper studies which candidates
occur in $V_B$, for the Lebesgue volume itself, and computes explicit
coefficients for non-resonant candidates attached to binomial edges of the
Newton polygon. The density of $V_B$ is fixed, so a candidate that is a pole of
$\int|f|^{2s}\varphi$ for some test function $\varphi$ need not occur in
$V_B$.

The monodromy gives necessary but not sufficient conditions for an exponent
to occur; occurrence and sign are decided by computing coefficients. For
instance, for $x^2-y^3$ the exponent $\frac73$ passes the monodromy test
(Proposition~\ref{thm:test}) and does not occur.

\emph{Results.} A component of the total transform of an embedded resolution,
with multiplicity $\nu$ and discrepancy $a$, gives the candidate $2(a+1)/\nu$
and the shifted candidates $2(a+1)/\nu+2k/\nu$, $k\ge1$. In
Section~\ref{sec:expansion} we show that $V_B$ has an expansion in the terms
$\eps^{\gamma}$ and $\eps^{\gamma}\log(1/\eps)$, where $\gamma$ runs over the
candidates, and that the coefficient of $\eps^{\gamma}\log(1/\eps)$ is a sum
of squared moduli of Taylor coefficients of the unit factor of the Jacobian
at the crossing points of the resolution, with positive weights
(Proposition~\ref{prop:global_expansion}). In particular it is never
negative. Changing $B$ affects only the coefficients of the pure powers with
exponent in $2\Z_{>0}$ (Proposition~\ref{prop:domain_independence}).

Section~\ref{sec:spectrum} relates the exponents to the monodromy. The
leading exponent is twice the log canonical threshold $\lct_0(f)$. If the
curve is singular at the origin and
is not an ordinary double point, the leading term carries a logarithm if and
only if at least two components of the minimal embedded resolution compute
$\lct_0(f)$, and then the monodromy has a Jordan block of size $2$
(Theorem~\ref{thm:leading}). For the other exponents we obtain a test that
excludes candidates by means of the monodromy (Proposition~\ref{thm:test}).

Section~\ref{sec:binomial} contains the main result. For a Newton
non-degenerate germ and an edge of its Newton polygon that carries exactly
two monomials, Theorem~\ref{thm:binomial} computes, under a non-resonance
condition, the coefficient of the exponent of the edge and, if the next
weighted level carries a single monomial, that of its first shifted
candidate. Each of them is a positive constant times a product of three
values of $\Gamma(z)/\Gamma(1-z)$, at arguments read off the Newton diagram,
and this decides whether the exponent occurs and with which sign. For
$x^4+x^2y^3+y^7$ the second coefficient of the expansion is negative and the
shifted candidate $\frac87$ occurs (Proposition~\ref{prop:two_edges}). For
$y^7+x^2y^3+x^3y^2+x^5$ the shifted candidate $\frac87$ is allowed by the
monodromy and does not occur (Example~\ref{ex:vanishing}).

Lebesgue measure is not invariant under analytic changes of coordinates, so
neither is the volume. This already affects the exponents that carry a
logarithm: the germs $xy$ and $xy(1+cxy)$, $c\ne0$, are right-equivalent, the
volume of the first one has a single logarithmic term, and that of the second
one has a logarithmic term at every exponent $2k+2$, $k\ge0$
(Proposition~\ref{prop:node_unit}).

The main new results are Theorem~\ref{thm:binomial} and
Proposition~\ref{prop:node_unit}; one special case of the former, for the edge
meeting the diagonal, also follows from earlier work, as explained below. The formula for the logarithmic
coefficients has a real counterpart, for non-degenerate functions, in the work
of Okada and Takeuchi~\cite{OkadaTakeuchi2013}, discussed below. The
description of the leading term combines the expansion with results of
Veys, Laeremans--Veys and Loeser, and the monodromy test follows from theorems
of Bernstein, Malgrange and A'Campo.

\emph{Relation with other work.}
Volume asymptotics of complex pairs in
arbitrary dimension and their divisorial exponents are studied, through
divisorial persistent homology, in~\cite{GrulhaDPH}.
The residue method behind the explicit coefficients is due to
Lichtin~\cite{Lichtin1989} and Blanco~\cite{Blanco2019}; Blanco determined
which candidates of a plane branch are poles of $|f|^{2s}$ for generic
branches. For Newton non-degenerate $f$, Denef, Nicaise and
Sargos~\cite{DNS2005} gave principal value formulas, over $\R$ and over $\C$,
for the residue at the largest non-trivial candidate pole; up to a non-zero
factor the residue depends only on the face of the Newton polyhedron meeting
the diagonal. Over $\R$ they made it explicit when that face is a simplex of
codimension one whose only points of the support are its vertices. For plane
curves, their complex formula covers the case $q=0$ of
Theorem~\ref{thm:binomial} for the edge meeting the diagonal, where the
principal value integral reduces to a Beta integral. For real phases and
amplitudes, Cho, Kamimoto and Nose~\cite{CKN2013} study the largest pole of
the local zeta function through the Newton polyhedra of both; their
non-degeneracy assumption does not apply to $|f|^2$. Aroca,
G\'omez-Morales and Le\'on-Cardenal~\cite{AGL2019} read the candidate poles
off the Newton polyhedron. For real analytic, convenient and non-degenerate
$f$ in $n$ variables, Okada and Takeuchi~\cite{OkadaTakeuchi2013} computed the
coefficients of the poles of order $n$ of $\int|f|^{\lambda}\varphi$ in terms
of derivatives, at the origins of the toric charts, of powers of the unit
factor of $f\circ\pi$, and proved vanishing theorems for candidate poles. For
non-degenerate plane curves, Proposition~\ref{prop:global_expansion}, in the
form~\eqref{eq:h_residue}, is the complex counterpart of their formula for
$n=2$ and a density equal to $1$ near $0$. Over $\C$ the derivatives appear as
squared moduli, which gives the sign, and we do not assume non-degeneracy.
Their explicit formulas do not cover the simple poles considered in
Theorem~\ref{thm:binomial}. This theorem covers every binomial
edge and the first shifted candidate, in the non-resonant case; in Proposition~\ref{prop:two_edges}
only $A_{5/6}$ comes from the edge meeting the diagonal. These works concern
poles and residues for test functions; we compute coefficients, with their
signs, of the volume $V_B$, whose density is fixed.

\section{Resolution data and known results}
\label{sec:setting}

Throughout, $U\subset\C^2$ is an open neighbourhood of the origin and
$f\colon U\to\C$ is a holomorphic function with $f(0)=0$ whose germ at $0$ is
reduced. We write $C=f^{-1}(0)$. Shrinking $U$, we assume that $df\neq0$ at
every point of $C\setminus\{0\}$, so that $0$ is the only possible singular
point of $C$. Volumes are taken with respect to Lebesgue measure on
$\C^2\cong\R^4$, and we write $\Le=\log(1/\eps)$.

\begin{definition}
\label{def:admissible}
An \emph{admissible domain} is a relatively compact open subset $B\subset U$
containing the origin whose boundary $\partial B$ is a smooth real
hypersurface transverse to $C$, with $B$ lying locally on one side of
$\partial B$. For such a domain we set
\[
V_B(\eps)=\Vol\bigl(B\cap\{|f|<\eps\}\bigr),\qquad \eps>0 .
\]
\end{definition}

Every sufficiently small ball $B_\delta$ centred at the origin is admissible,
since small spheres are transverse to $C$~\cite[Cor.~2.9]{Milnor1968}.

\emph{Embedded resolutions.} We use the classical theory of embedded
resolutions of plane curves~\cite{CasasAlvero2000,Wall}. An \emph{embedded resolution} of $C$ is a
composition of point blow-ups $\pi\colon\widetilde X\to U$ over $0$ such that the total transform
$\pi^{-1}(C)=E_1\cup\cdots\cup E_r\cup\widetilde C$ has simple normal
crossings: the exceptional components $E_i\simeq\mathbb P^1$ and the
branches $\widetilde C_1,\dots,\widetilde C_b$ of the strict transform are
smooth, at most two pass through any point, and they meet transversally;
$\pi$ is an isomorphism over $U\setminus\{0\}$. The minimal embedded
resolution exists and is unique; if $C$ is smooth or has an ordinary double
point, the identity is an embedded resolution, with $r=0$. We denote by
$\cT=\{E_1,\dots,E_r,\widetilde C_1,\dots,\widetilde C_b\}$ the set of
components of the total transform. For $D\in\cT$ let
$\nu_D=\ord_D(f\circ\pi)$ and $a_D=\ord_D(\Jac\pi)$ be the
\emph{multiplicity} and the \emph{discrepancy} of $D$, where $\Jac\pi$ is the
complex Jacobian determinant of $\pi$ in local holomorphic coordinates. We
write
$\nu_i=\nu_{E_i}$ and $a_i=a_{E_i}$. Since $f$ is reduced and $\pi$ is an
isomorphism off the exceptional divisor, $\nu_{\widetilde C_j}=1$ and
$a_{\widetilde C_j}=0$.

For $D\in\cT$ the \emph{divisorial exponent} and the \emph{volumetric
exponent} of $D$ are $\lambda_D=(a_D+1)/\nu_D$ and
$\gamma_D=2\lambda_D=2(a_D+1)/\nu_D$, and we write $\lambda_i=\lambda_{E_i}$, $\gamma_i=\gamma_{E_i}$. Thus
$\lambda_{\widetilde C_j}=1$ and $\gamma_{\widetilde C_j}=2$. The
\emph{candidate set} of $\pi$ is
\begin{equation}\label{eq:candidates}
\cG_\pi=\bigcup_{D\in\cT}\Bigl\{\gamma_D+\frac{2k}{\nu_D}:\ k\in\Z_{\ge0}\Bigr\},
\end{equation}
a finite union of arithmetic progressions. The \emph{log canonical
threshold} of $f$ at the origin is~\cite[\S8]{Kollar1997}
\begin{equation}\label{eq:lct}
\lct_0(f)=\min_{D\in\cT}\lambda_D ,
\end{equation}
a number independent of the resolution; the minimum is taken over all
components, strict transform included, so $\lct_0(f)\le1$, and
$\lct_0(xy)=1$. For an exceptional component $E_i$ the \emph{open stratum}
is $E_i^\circ=E_i\setminus\bigl(\bigcup_{j\neq i}E_j\cup\widetilde C\bigr)$,
and $E_i$ is a \emph{rupture component} if it meets at least three other
components of the total transform, that is, if $\chi(E_i^\circ)<0$. Let
$d_i=\#\{j\neq i:E_i\cap E_j\neq\varnothing\}$ and
$s_i=\#(E_i\cap\widetilde C)$ be the valency of $E_i$ in the dual graph of the exceptional divisor and the
number of points of $E_i$ on the strict transform. Since $E_i^\circ$ is
$\mathbb P^1$ minus $d_i+s_i$ points, $\chi(E_i^\circ)=2-d_i-s_i$.

\emph{Lebesgue measure and the Mellin transform.} The real Jacobian
determinant of a holomorphic map is the squared modulus of the complex
one~\cite[Ch.~I]{Range1986}. The exponents of an expansion of a distribution
function are read off the poles of its Mellin transform, by integration by
parts and $\int_0^1\eps^{2s-1+\gamma}\Le^{\,j}\,d\eps=j!\,(2s+\gamma)^{-j-1}$, for
$\operatorname{Re}(2s+\gamma)>0$. We
use this classical dictionary~\cite{Jeanquartier1970,Igusa1974,Barlet1982} in
the following form.

\begin{proposition}
\label{prop:mellin}
Let $B$ be an admissible domain, let $\mu$ be a finite positive Borel measure
on $B$ which has a bounded density with respect to Lebesgue measure, let
$V_\mu(\eps)=\mu(\{|f|<\eps\})$, and assume that
\[
V_\mu(\eps)=\sum_{\gamma\in\cG,\ \gamma<N}\bigl(A_\gamma+A'_\gamma\Le\bigr)\eps^{\gamma}
+O\bigl(\eps^{N}\Le\bigr)\qquad\text{for every }N>0,
\]
where $\cG\subset\R_{>0}$ has finitely many elements below any bound. Then
$Z_\mu(s)=\int_B|f|^{2s}\,d\mu$, $\operatorname{Re}s>0$, extends to a
meromorphic function on $\C$ whose poles are contained in
$\{-\gamma/2:\gamma\in\cG\}$ and have order at most $2$. The principal part of
$Z_\mu$ at $s=-\gamma/2$ is
\begin{equation}\label{eq:principal_part}
\frac{\gamma A'_\gamma}{(2s+\gamma)^2}+\frac{\gamma A_\gamma-A'_\gamma}{2s+\gamma}.
\end{equation}
In particular $-\gamma/2$ is a pole of $Z_\mu$ if and only if
$(A_\gamma,A'_\gamma)\neq(0,0)$, and it is a double pole if and only if
$A'_\gamma\neq0$.
\end{proposition}

For $\mu$ equal to Lebesgue measure on $B$ we write
$Z_B(s)=\int_B|f|^{2s}\,d\Vol$.

\emph{The Bernstein--Sato polynomial and the monodromy.} The local
Bernstein--Sato polynomial $b_f(s)$ of $f$ at the origin is the monic
polynomial of smallest degree for which there is a functional equation
$P(s)f^{s+1}=b_f(s)f^{s}$ on a neighbourhood of $0$, with $P(s)$ a
differential operator with holomorphic coefficients depending polynomially
on $s$. It exists, its roots are negative rational numbers, and
$b_f(-1)=0$~\cite{Bernstein1972,Kashiwara1976},
\cite[Thm.~10.1 and Def.~10.4]{Kollar1997}. Let $F$ be the Milnor fibre of
$f$ at the origin and let $M_q\colon H_q(F;\C)\to H_q(F;\C)$ be the
monodromy~\cite{Milnor1968}. Since $f$ is reduced, $F$ is connected, $M_0$ is
the identity, and $H_1(F;\C)$ has dimension $\mu(f)$, the Milnor number. By
the monodromy theorem the Jordan blocks of $M_1$ have size at most $2$. The
monodromy acting on $H^1(F;\C)$ is the transpose of $M_1$ or of $M_1^{-1}$,
according to the convention, so it has the Jordan block sizes of $M_1$, and
its eigenvalues are those of $M_1$ or their inverses.

\begin{theorem}[Bernstein~\cite{Bernstein1972}, Malgrange~\cite{Malgrange1975}]
\label{thm:bernstein}
Let $U_0$ be a neighbourhood of $0$ on which the functional equation holds.
\begin{enumerate}
\item[(a)] For every smooth function $\varphi$ with compact support in $U_0$,
$Z_\varphi(s)=\int|f|^{2s}\varphi\,d\Vol$, $\operatorname{Re}s>0$, extends to
a meromorphic function on $\C$. Its poles are of the form $-\alpha-k$ with
$b_f(-\alpha)=0$ and $k\in\Z_{\ge0}$.
\item[(b)] If $-\alpha$ is a root of the reduced Bernstein--Sato polynomial
$b_f(s)/(s+1)$, then $e^{-2\pi i\alpha}$ is an eigenvalue of the monodromy
on $H^1(F;\C)$.
\end{enumerate}
\end{theorem}

For~(a) see \cite[Thm.~5.3.2 and the remarks after it]{Igusa2000}, where $f$
is a polynomial. The proof uses only the functional equation, its complex
conjugate and integration by parts, so it applies to a holomorphic germ $f$
and to test functions $\varphi$ with support in $U_0$.

The \emph{monodromy zeta function} of $f$ is
$\zeta_f(t)=\prod_{q\ge0}\det(I-t\,M_q)^{(-1)^{q+1}}$. Since $F$ is a
connected surface with boundary and $M_0$ is the identity,
$\zeta_f(t)=\Delta_1(t)/(1-t)$ with $\Delta_1(t):=\det(I-t\,M_1)$, a
polynomial of degree $\mu(f)$ whose roots are the inverses of the eigenvalues
of $M_1$. By A'Campo's formula~\cite{ACampo1975}, for an embedded resolution
with $r\ge1$ exceptional components,
$\zeta_f(t)=\prod_{i=1}^r(1-t^{\nu_i})^{-\chi(E_i^{\circ})}$, with our
convention for the alternating product. Since
$\chi(E_i^\circ)=2-d_i-s_i$, this reads
\begin{equation}\label{eq:zeta_ds}
\zeta_f(t)=\prod_{i=1}^r\bigl(1-t^{\nu_i}\bigr)^{\,d_i+s_i-2},
\qquad
\Delta_1(t)=(1-t)\prod_{i=1}^r\bigl(1-t^{\nu_i}\bigr)^{\,d_i+s_i-2}.
\end{equation}

\begin{theorem}[Veys~\cite{Veys1995}, Laeremans--Veys~\cite{LaeremansVeys1999}, Loeser~\cite{Loeser1988}]
\label{thm:veys}
Assume that $C$ is singular at $0$ and is not an ordinary double point, and
let $\pi$ be the minimal embedded resolution.
\begin{enumerate}
\item[(a)] The components $D\in\cT$ with $\lambda_D=\lct_0(f)$ are
exceptional and form a connected part $\mathcal M$ of the dual graph of the
total transform. Either $\mathcal M$ is a single rupture component, or it is
a chain of exceptional components whose two end components are rupture
components.
\item[(b)] If $\mathcal M$ has more than one component, then
$\lct_0(f)=1/N$ for some integer $N\ge2$, $(s+1/N)^2$ divides $b_f(s)$,
and $e^{-2\pi i/N}$ is an eigenvalue of the monodromy on $H^1(F;\C)$ with a
Jordan block of size $2$.
\end{enumerate}
\end{theorem}

Part~(a) and the value of $\lct_0(f)$ in~(b) are due to Veys and
Laeremans--Veys~\cite[Thm.~4 and \S0.5]{MTV2010}. (In general
$\mathcal M$ may contain a branch, giving $\lct_0(f)=1$; this is excluded
here, since $\lct_0(f)<1$ for a singular reduced germ that is not an
ordinary double point.) In particular $2\lct_0(f)$ is the
volumetric exponent of a rupture component. The rest of~(b) is Loeser's
theorem~\cite[\S\S0.5, 1.2 and 2.2]{MTV2010}: the hypothesis makes $-1/N$ a
double pole of the local topological zeta function of $f$; the product of
$b_f$ and this function is a polynomial, which gives the double root, and a
double pole different from $-1$ produces a Jordan block of size $2$.

\section{The expansion}
\label{sec:expansion}

Fix $\delta>0$. In one variable, let $m\in\Z_{>0}$, $b\in\Z_{\ge0}$ and let
$\varphi\colon[0,\delta]\to\R$ be smooth, with Taylor coefficients
$\varphi_k=\varphi^{(k)}(0)/k!$. For $0<\eps<\delta^m$ the condition
$x^m<\eps$ already forces $x<\eps^{1/m}<\delta$, and Taylor's formula gives,
for every $K\ge0$,
\begin{equation}\label{eq:onevar}
\int_{\{0<x<\delta:\ x^m<\eps\}}\varphi(x)\,x^b\,dx
=\sum_{k=0}^{K-1}\frac{\varphi_k}{b+1+k}\,\eps^{(b+1+k)/m}
+O\bigl(\eps^{(b+1+K)/m}\bigr).
\end{equation}
There are no logarithms and the outer bound $\delta$ plays no role.

In two variables, let $m_1,m_2\in\Z_{>0}$, $b_1,b_2\in\Z_{\ge0}$, and set
\[
\gamma_1=\frac{b_1+1}{m_1},\qquad\gamma_2=\frac{b_2+1}{m_2},\qquad
\Rreg=\bigl\{(x,y)\in(0,\delta)^2:\ x^{m_1}y^{m_2}<\eps\bigr\}.
\]
Unlike the one-variable case, $\Rreg$ reaches the outer boundary of the box
however small $\eps$ is: for $0<\eps<\delta^{m_1+m_2}$ it contains the strips $(0,x^*)\times(0,\delta)$ and
$(0,\delta)\times(0,y^*)$, where $x^*=(\eps/\delta^{m_2})^{1/m_1}$ and
$y^*=(\eps/\delta^{m_1})^{1/m_2}$.
We say that a smooth function $\psi$ on
$[0,\delta]^2$ is \emph{even in each variable} if it extends to a smooth
function on $[-\delta,\delta]^2$ with $\psi(-x,y)=\psi(x,y)=\psi(x,-y)$.

\begin{proposition}
\label{prop:monomial_expansion}
Let $\psi\colon[0,\delta]^2\to\R$ be smooth, put
$c_{pq}=\partial_x^p\partial_y^q\psi(0,0)/(p!\,q!)$, and let
$I(\eps)=\int_{\Rreg}\psi(x,y)\,x^{b_1}y^{b_2}\,dx\,dy$ and
$\mathcal E=\{\gamma_1+p/m_1:p\ge0\}\cup\{\gamma_2+q/m_2:q\ge0\}$.
There are constants $A_\alpha$, $A'_\alpha$ $(\alpha\in\mathcal E)$ such that,
for every $N>0$,
\begin{equation}\label{eq:monomial_expansion}
I(\eps)=\sum_{\alpha\in\mathcal E,\ \alpha<N}\bigl(A_\alpha+A'_\alpha\Le\bigr)\eps^{\alpha}
+O\bigl(\eps^{N}\Le\bigr),\qquad\eps\to0^+ .
\end{equation}
Moreover:
\begin{enumerate}
\item[(i)] $A'_\alpha=0$ unless $\alpha=\gamma_1+p/m_1=\gamma_2+q/m_2$ for
some, necessarily unique, pair $(p,q)\in\Z_{\ge0}^2$, and in that case
$A'_\alpha=c_{pq}/(m_1m_2\alpha)$. In particular, if $\gamma_1=\gamma_2=\gamma$ then
$A'_\gamma=\psi(0,0)/(m_1m_2\gamma)$.
\item[(ii)] If $\gamma_1<\gamma_2$, then
\[
A_{\gamma_1}=\frac{1}{b_1+1}\int_0^{\delta}\psi(0,y)\,y^{\,m_2(\gamma_2-\gamma_1)-1}\,dy .
\]
\item[(iii)] If $\psi$ is even in each variable, then $A_\alpha=A'_\alpha=0$
unless $\alpha\in\mathcal E^{\mathrm{ev}}=\{\gamma_1+2k/m_1:k\ge0\}\cup\{\gamma_2+2k/m_2:k\ge0\}$,
and in {\rm(i)} only pairs $(p,q)$ with $p$ and $q$ even contribute.
\end{enumerate}
\end{proposition}

\begin{proof}
\emph{Step 1: constant amplitude.} For $0<\eps<\delta^{m_1+m_2}$,
$I_0(\eps)=\int_{\Rreg}x^{b_1}y^{b_2}\,dx\,dy$ is a combination of
$\eps^{\gamma_1}$ and $\eps^{\gamma_2}$ if $\gamma_1\neq\gamma_2$, and equals
$(m_1m_2\gamma)^{-1}\eps^\gamma\Le$ plus a constant times $\eps^\gamma$ if
$\gamma_1=\gamma_2=:\gamma$. Indeed, integrate first in $y$. For fixed $x\in(0,\delta)$ the
constraint reads $y<Y(x):=(\eps/x^{m_1})^{1/m_2}$. Let
$x^*=(\eps/\delta^{m_2})^{1/m_1}$; since $\eps<\delta^{m_1+m_2}$ we have
$0<x^*<\delta$, and $Y(x)\ge\delta$ exactly when $x\le x^*$. Hence
\[
I_0(\eps)=\frac{\delta^{b_2+1}}{b_2+1}\int_0^{x^*}x^{b_1}\,dx
+\frac1{b_2+1}\int_{x^*}^{\delta}x^{b_1}Y(x)^{b_2+1}\,dx .
\]
The first term is a constant times $(x^*)^{b_1+1}$, that is, a constant times
$\eps^{\gamma_1}$. In the second term $Y(x)^{b_2+1}=\eps^{\gamma_2}x^{-m_1\gamma_2}$,
so with $\beta:=b_1+1-m_1\gamma_2=m_1(\gamma_1-\gamma_2)$ it equals
$\eps^{\gamma_2}(b_2+1)^{-1}\int_{x^*}^{\delta}x^{\beta-1}\,dx$. If $\beta\neq0$,
this is a combination of $\eps^{\gamma_2}$ and
$\eps^{\gamma_2}(x^*)^{\beta}$, a constant times $\eps^{\gamma_1}$. If
$\beta=0$, the integral is
$\log(\delta/x^*)=\tfrac1{m_1}\Le+\bigl(1+\tfrac{m_2}{m_1}\bigr)\log\delta$, and
the coefficient of $\eps^\gamma\Le$ is $1/((b_2+1)m_1)=1/(m_1m_2\gamma)$.

\emph{Step 2: amplitude depending on one variable.} Let
$g\colon[0,\delta]\to\R$ be smooth, with Taylor coefficients
$g_q=g^{(q)}(0)/q!$, and let
$K(\eps)=\int_{\Rreg}x^{b_1}y^{b_2}\,g(y)\,dx\,dy$. Put
$q_0=m_2(\gamma_1-\gamma_2)$ and $\theta_q=\gamma_2+q/m_2$. We show that for
every integer $Q\ge0$ with $\theta_Q>\gamma_1$,
\begin{equation}\label{eq:onevar_amplitude}
K(\eps)=\bigl(A+A'\Le\bigr)\eps^{\gamma_1}
+\sum_{\substack{0\le q<Q\\ q\neq q_0}}a_q\,\eps^{\theta_q}
+O\bigl(\eps^{\theta_Q}\bigr),\qquad\eps\to0^+,
\end{equation}
where $a_q$ is a multiple of $g_q$, $A'=g_{q_0}/(m_1m_2\gamma_1)$ if
$q_0\in\Z_{\ge0}$ and $A'=0$ otherwise, and $A$ is a constant which, if
$\gamma_1<\gamma_2$, equals
\begin{equation}\label{eq:A_leading}
A=\frac{1}{b_1+1}\int_0^{\delta}g(y)\,y^{\,m_2(\gamma_2-\gamma_1)-1}\,dy .
\end{equation}
Integrate first in $x$. Let $y^*=(\eps/\delta^{m_1})^{1/m_2}$. For $y\le y^*$
the variable $x$ ranges over $(0,\delta)$, and for $y>y^*$ over
$(0,\eps^{1/m_1}y^{-m_2/m_1})$. With $\tau:=b_2-m_2\gamma_1$, so that
$\tau+1=m_2(\gamma_2-\gamma_1)=-q_0$, we get
\begin{equation}\label{eq:K_split}
K(\eps)=\frac{\delta^{b_1+1}}{b_1+1}\int_0^{y^*}y^{b_2}g(y)\,dy
+\frac{\eps^{\gamma_1}}{b_1+1}\int_{y^*}^{\delta}y^{\tau}g(y)\,dy .
\end{equation}
By \eqref{eq:onevar}, the first integral is
$\sum_{q<Q}g_q(y^*)^{b_2+q+1}/(b_2+q+1)+O((y^*)^{b_2+Q+1})$, and
$(y^*)^{b_2+q+1}=\eps^{\theta_q}\delta^{-m_1\theta_q}$.
For the second integral write $g(y)=\sum_{q<Q}g_qy^q+y^Q\tilde g(y)$ with
$\tilde g$ bounded. For $q\neq q_0$,
\[
\int_{y^*}^{\delta}y^{\tau+q}\,dy
=\frac{\delta^{\tau+q+1}-(y^*)^{\tau+q+1}}{\tau+q+1},
\]
while for $q=q_0$ the integral is
$\log(\delta/y^*)=\tfrac1{m_2}\Le+\bigl(1+\tfrac{m_1}{m_2}\bigr)\log\delta$.
Since $\theta_Q>\gamma_1$ means $\tau+Q>-1$, the function $y^{\tau+Q}\tilde g$
is integrable on $(0,\delta)$ and
\[
\int_{y^*}^{\delta}y^{\tau+Q}\tilde g(y)\,dy
=\int_0^{\delta}y^{\tau+Q}\tilde g(y)\,dy+O\bigl((y^*)^{\tau+Q+1}\bigr).
\]
Moreover $\eps^{\gamma_1}(y^*)^{\tau+q+1}
=\eps^{\theta_q}\delta^{-m_1(\theta_q-\gamma_1)}$. Collecting terms we obtain
\eqref{eq:onevar_amplitude}: a logarithm arises only from $q=q_0$, with
$A'=g_{q_0}/((b_1+1)m_2)=g_{q_0}/(m_1m_2\gamma_1)$; for $q\ne q_0$ the
coefficient of $\eps^{\theta_q}$ is
$a_q=-g_q\,\delta^{-m_1(\theta_q-\gamma_1)}/(m_1m_2\theta_q(\theta_q-\gamma_1))$;
and the constant terms make up $A$. If $\gamma_1<\gamma_2$, then $\tau>-1$,
the function $y^\tau g$ is integrable, $q_0<0$, and the constant terms add up
to $(b_1+1)^{-1}\int_0^\delta y^\tau g(y)\,dy$, which
is~\eqref{eq:A_leading}.

\emph{Step 3: general amplitude.} Fix $N>0$ and choose integers $P,Q\ge1$ with $\gamma_1+P/m_1\ge N$ and
$\gamma_2+Q/m_2>\max(N,\gamma_1+P/m_1)$. Taylor's formula in the variable $x$, with integral
remainder, gives
\[
\psi(x,y)=\sum_{p<P}x^p\psi_p(y)+x^P r_P(x,y),\qquad
\psi_p(y)=\frac{\partial_x^p\psi(0,y)}{p!},
\]
with $r_P$ smooth on $[0,\delta]^2$. Applying Taylor's formula in $y$ to
$r_P$ we get
\begin{equation}\label{eq:double_taylor}
\psi(x,y)=\sum_{p<P}x^p\psi_p(y)+\sum_{q<Q}x^Py^q\,r_{P,q}(x)+x^Py^Q\,r(x,y),
\end{equation}
where the functions $r_{P,q}$ are smooth on $[0,\delta]$ and $r$ is bounded
on $[0,\delta]^2$. We integrate the three groups of terms against
$x^{b_1}y^{b_2}$ over $\Rreg$.

The last term is bounded in absolute value by
$\sup|r|\int_{\Rreg}x^{b_1+P}y^{b_2+Q}dx\,dy$, which by
Step~1 is
$O(\eps^{\min(\gamma_1+P/m_1,\,\gamma_2+Q/m_2)}\Le)=O(\eps^N\Le)$.

To the term $x^p\psi_p(y)$ we apply Step~2 with
$b_1$ replaced by $b_1+p$, $g=\psi_p$ and this $Q$; its hypothesis
$\gamma_2+Q/m_2>\gamma_1+p/m_1$ holds because $p<P$. Its contribution is a term
$(A+A'\Le)\eps^{\gamma_1+p/m_1}$, a finite sum of terms
$a_q\eps^{\gamma_2+q/m_2}$, and a remainder $O(\eps^N)$. The Taylor
coefficients of $\psi_p$ are $(\psi_p)_q=c_{pq}$, so the coefficient of
$\eps^{\alpha}\Le$, $\alpha=\gamma_1+p/m_1$, vanishes unless
$q:=m_2(\alpha-\gamma_2)$ is a nonnegative integer, and then equals
$c_{pq}/(m_1m_2\alpha)$.

To the term $x^Py^q\,r_{P,q}(x)$ we apply Step~2
with the roles of the two variables exchanged, the exponents being $b_2+q$
and $b_1+P$, the amplitude $r_{P,q}(x)$, and a truncation order $P'$ in $x$
with $\gamma_1+(P+P')/m_1>\max(N,\gamma_2+q/m_2)$. Its contribution is a term
$(\tilde A+\tilde A'\Le)\eps^{\gamma_2+q/m_2}$, a finite sum of pure powers
with exponents of the form $\gamma_1+(P+p')/m_1\ge N$, and a remainder
$O(\eps^N)$. Here $\tilde A'\neq0$ requires
$\gamma_2+q/m_2=\gamma_1+(P+p')/m_1$ for some integer $p'\ge0$, hence
$\gamma_2+q/m_2\ge N$. So these terms contribute no logarithm at exponents
smaller than $N$.

Summing up, we obtain \eqref{eq:monomial_expansion} for the chosen $N$, with
exponents in $\mathcal E$. The coefficients of an asymptotic expansion in the
scale $\eps^\alpha\Le^{j}$ are unique, so $A_\alpha$ and $A'_\alpha$ do not
depend on $N$, $P$, $Q$. The description of the logarithmic coefficients in
(i) has been established along the way; uniqueness of $(p,q)$ is clear since
$p=m_1(\alpha-\gamma_1)$ and $q=m_2(\alpha-\gamma_2)$.

For (ii), assume $\gamma_1<\gamma_2$. Among all the terms above, only
$x^0\psi_0(y)=\psi(0,y)$ contributes at the exponent $\gamma_1$, and by
\eqref{eq:A_leading} its coefficient is the stated integral.

For (iii), if $\psi$ is even in each variable then $\psi_p\equiv0$ for odd
$p$, each $\psi_p$ is even, so that $c_{pq}=0$ for odd $q$, and $r_P$ is even
in $y$, so that $r_{P,q}\equiv0$ for odd $q$. Since the coefficients $a_q$ of
Step~2 are multiples of the Taylor coefficients of
the amplitude, all exponents smaller than $N$ that occur belong to
$\mathcal E^{\mathrm{ev}}$.
\end{proof}

Since $\Rreg$ contains strips along both axes, the coefficients $A_\alpha$
depend on $\psi$ along the whole of each axis; only the logarithmic
coefficients $A'_\alpha$ are determined by the Taylor coefficients of $\psi$
at the origin.

Let $p$ be a point of the total transform and let
$(z_1,z_2)$ be holomorphic coordinates centred at $p$ in which
$f\circ\pi=u(z)\,z_1^{\nu_1}z_2^{\nu_2}$ and
$\Jac\pi=q(z)\,z_1^{a_1}z_2^{a_2}$, with $u$, $q$ units, $\nu_1\ge1$ and
$\nu_2\ge0$. The unit $u$ enters the \emph{domain} of integration and not
only the density, but it can be removed: on a polydisc, $u$ has a holomorphic
$\nu_1$-th root $v$, $v^{\nu_1}=u$, and $\xi=(z_1v(z),z_2)$ are
holomorphic coordinates centred at $p$, preserving the two axes, in which
\begin{equation}\label{eq:normal_form}
f\circ\pi=\xi_1^{\nu_1}\xi_2^{\nu_2},\qquad
\pi^*d\Vol=\Theta(\xi)\,|\xi_1|^{2a_1}|\xi_2|^{2a_2}\,d\Vol(\xi),
\end{equation}
with $\Theta$ smooth and strictly positive (Section~\ref{sec:setting}). More precisely, the pull-back of the
holomorphic $2$-form $dx\wedge dy$ is
\begin{equation}\label{eq:Hp}
\pi^*(dx\wedge dy)=\xi_1^{a_1}\xi_2^{a_2}H_p(\xi)\,d\xi_1\wedge d\xi_2,\qquad
H_p(\xi)=\sum_{i,j\ge0}h^{(p)}_{ij}\xi_1^i\xi_2^j,
\end{equation}
with $H_p$ holomorphic and $H_p(0)\neq0$, and $\Theta=|H_p|^2$. The
coordinates $\xi$ are not unique, and an individual coefficient $h^{(p)}_{ij}$
may depend on their choice. In polar coordinates $\xi_j=r_je^{i\theta_j}$ one has
$d\Vol(\xi)=r_1r_2\,dr_1\,dr_2\,d\theta_1\,d\theta_2$, so the radial weight is
$r_1^{2a_1+1}r_2^{2a_2+1}$ and the exponents $b_j$ of the monomial model are
\begin{equation}\label{eq:b_from_a}
b_j=2a_j+1,\qquad
\frac{b_j+1}{\nu_j}=\frac{2(a_j+1)}{\nu_j}=\gamma_j .
\end{equation}
This is the origin of the factor $2$ between divisorial and volumetric
exponents; for instance, for $f(z)=z^2$ on $\C$ one has $\lambda=\tfrac12$ and
$\Vol\{|z|^2<\eps\}=\pi\eps$.

\begin{proposition}
\label{prop:global_expansion}
Let $B$ be an admissible domain and $\pi$ an embedded resolution of $C$.
There are constants $A_\gamma$, $A'_\gamma$ $(\gamma\in\cG_\pi)$ such that, for
every $N>0$,
\begin{equation}\label{eq:global_expansion}
V_B(\eps)=\sum_{\gamma\in\cG_\pi,\ \gamma<N}\bigl(A_\gamma+A'_\gamma\Le\bigr)\eps^{\gamma}
+O\bigl(\eps^{N}\Le\bigr),\qquad\eps\to0^+ ,
\end{equation}
and
\begin{equation}\label{eq:log_coefficient}
A'_\gamma=\frac{(2\pi)^2}{\gamma}\sum_{p,k,k'}\frac{|h^{(p)}_{kk'}|^2}{\nu_D\,\nu_{D'}}\ \ge0,
\end{equation}
where the sum is over the crossing points $p\in D\cap D'$ of two distinct
components $D,D'\in\cT$ and the pairs of integers $k,k'\ge0$ such that
\begin{equation}\label{eq:resonance}
\gamma=\gamma_D+\frac{2k}{\nu_D}=\gamma_{D'}+\frac{2k'}{\nu_{D'}} ,
\end{equation}
and $h^{(p)}_{kk'}$ are the coefficients in \eqref{eq:Hp}, with $D=\{\xi_1=0\}$
and $D'=\{\xi_2=0\}$. In particular $A'_\gamma=0$ unless two intersecting
components satisfy~\eqref{eq:resonance}, and $\eps^\gamma\Le$ occurs if and
only if $h^{(p)}_{kk'}\neq0$ for one such crossing point and pair.
\end{proposition}

\begin{proof}
The set $K=\pi^{-1}(\overline B)$ is compact because $\pi$ is proper, and so
is $T=\pi^{-1}(C)\cap K$. By the change of variables formula,
\begin{equation}\label{eq:pullback}
V_B(\eps)=\int_{\pi^{-1}(B)}\mathbf 1_{\{|f\circ\pi|<\eps\}}\,\bigl|\Jac\pi\bigr|^2\,d\Vol ,
\end{equation}
where $|\Jac\pi|^2d\Vol$ denotes the pull-back of Lebesgue measure, a smooth
measure on $\widetilde X$. We cover $T$ by finitely many coordinate open sets
of three types.

\emph{Type I.} A point of $T$ lying on two components of the total transform
is called a crossing point. There are finitely many of them, and they lie in
$\pi^{-1}(0)\subset\pi^{-1}(B)$. For each crossing point $p$, lying on
$D_1,D_2\in\cT$ with data $(\nu_j,a_j)$, we take coordinates $\xi$ as in
\eqref{eq:normal_form}, defined on an open set $W_p\subset\pi^{-1}(B)$ which
they map onto a polydisc $\{|\xi_1|<\delta_p,\ |\xi_2|<\delta_p\}$, with
$D_j\cap W_p=\{\xi_j=0\}$. We choose the sets $W_p$ with pairwise disjoint
closures.

\emph{Type II.} For each point $p\in T\cap\pi^{-1}(B)$ which is not a crossing
point, lying on a single component $D$ with data $(\nu,a)$, we take
coordinates as in \eqref{eq:normal_form} with $\nu_2=a_2=0$, on an open set
$W\subset\pi^{-1}(B)$ containing no crossing point, mapped onto a polydisc,
such that $D\cap W=\{\xi_1=0\}$.

\emph{Type III.} Let $p\in T\cap\pi^{-1}(\partial B)$. Then $\pi(p)\in
C\cap\partial B$ is different from $0$, $\pi$ is a local biholomorphism at
$p$, the point $p$ lies on a single branch of $\widetilde C$, and
$d(f\circ\pi)(p)\neq0$. We choose coordinates $\xi=(\xi_1,\xi_2)$ centred at $p$
with $\xi_1=f\circ\pi$, on an open set $W$ containing no crossing point; the
pull-back of Lebesgue measure is $\Theta(\xi)\,d\Vol(\xi)$ with $\Theta$ smooth
and positive, and $\pi^{-1}(B)\cap W=\{\varrho<0\}$ for a smooth real function
$\varrho$ with $\varrho(p)=0$. Transversality of $\partial B$ and $C$ at
$\pi(p)$ means that the restriction of $d\varrho(p)$ to the tangent plane
$\{d\xi_1=0\}$ of $\widetilde C$ is non-zero.

By compactness, finitely many sets $W_1,\dots,W_M$ of these three types cover
$T$; all the sets $W_p$ of type I are among them. Choose open sets
$W'_\alpha$ with compact closure in $W_\alpha$ that still cover $T$, and let
$W_0=\widetilde X\setminus\bigcup_{\alpha\ge1}\overline{W'_\alpha}$. Then
$W_0,W_1,\dots,W_M$ cover $\widetilde X$, and $|f\circ\pi|\ge c$ on $W_0\cap K$
for some $c>0$, since $K\setminus\bigcup_{\alpha\ge1}W'_\alpha$ is compact and
disjoint from $T$. Let $(\rho_\alpha)_{0\le\alpha\le M}$ be a smooth partition
of unity subordinate to this cover, with $\rho_\alpha$ compactly supported in
$W_\alpha$ for $\alpha\ge1$. By construction a crossing point $p$ belongs to no
set of the cover other than $W_p$, and it has a neighbourhood which does not
meet the supports of the other functions of the partition, so that
\begin{equation}\label{eq:rho_at_crossing}
\rho_{W_p}=1\quad\text{in a neighbourhood of } p .
\end{equation}
By \eqref{eq:pullback}, for $\eps<c$ we have $V_B(\eps)=\sum_{\alpha\ge1}V_\alpha(\eps)$
with
\[
V_\alpha(\eps)=\int_{W_\alpha\cap\pi^{-1}(B)}\rho_\alpha\,
\mathbf 1_{\{|f\circ\pi|<\eps\}}\,\bigl|\Jac\pi\bigr|^2\,d\Vol .
\]

\emph{Type I.} With $\Psi=\rho_\alpha\Theta$, smooth and compactly supported in
the polydisc of radius $\delta_p$, polar coordinates $\xi_j=r_je^{i\theta_j}$
give
\begin{equation}\label{eq:typeI}
V_\alpha(\eps)=\int_{\{(r_1,r_2)\in(0,\delta_p)^2:\ r_1^{\nu_1}r_2^{\nu_2}<\eps\}}
\psi(r_1,r_2)\,r_1^{2a_1+1}r_2^{2a_2+1}\,dr_1\,dr_2,
\end{equation}
\[
\psi(r_1,r_2)=\int_0^{2\pi}\!\!\int_0^{2\pi}
\Psi\bigl(r_1e^{i\theta_1},r_2e^{i\theta_2}\bigr)\,d\theta_1\,d\theta_2 .
\]
The function $\psi$ is smooth and, as the same formula defines it for
negative $r_j$ and the substitution $\theta_j\mapsto\theta_j+\pi$ shows, it
is even in each variable. Proposition~\ref{prop:monomial_expansion}, with
$m_j=\nu_j$ and $b_j=2a_j+1$, applies. By \eqref{eq:b_from_a} and part~(iii)
of that proposition, $V_\alpha$ has an expansion of the form
\eqref{eq:global_expansion} with exponents in
$\{\gamma_{D_1}+2k/\nu_1\}\cup\{\gamma_{D_2}+2k/\nu_2\}\subset\cG_\pi$, and by
part~(i) logarithms occur only at exponents satisfying \eqref{eq:resonance}
for the pair $D_1,D_2$.

\emph{Type II.} With $\Psi=\rho_\alpha\Theta$ we get
\[
V_\alpha(\eps)=\int_0^{\eps^{1/\nu}}\varphi(r)\,r^{2a+1}\,dr,\qquad
\varphi(r)=\int_0^{2\pi}\!\!\int_{\C}\Psi\bigl(re^{i\theta},\xi_2\bigr)\,d\Vol(\xi_2)\,d\theta ,
\]
for $\eps$ small. Again $\varphi$ is smooth and even, so its odd Taylor
coefficients vanish, and \eqref{eq:onevar} gives an expansion in pure powers
with exponents $(2a+2+2k)/\nu=\gamma_D+2k/\nu$, $k\ge0$.

\emph{Type III.} Here
\[
V_\alpha(\eps)=\int_{\{|\xi_1|<\eps\}}G(\xi_1)\,d\Vol(\xi_1),\quad
G(\xi_1)=\int_{\{\xi_2:\,\varrho(\xi_1,\xi_2)<0\}}\Psi(\xi_1,\xi_2)\,d\Vol(\xi_2),
\]
with $\Psi=\rho_\alpha\Theta$. We claim that, after shrinking $W$, the
function $G$ is smooth. Write $\xi_2=u+iv$; by transversality we may assume
$\partial\varrho/\partial u\neq0$ on $W$. Then $(\xi_1,u,v)\mapsto(\xi_1,t,v)$,
$t=\varrho(\xi_1,u,v)$, is a diffeomorphism onto its image which preserves the
fibres $\{\xi_1=\text{const}\}$, and
$G(\xi_1)=\int_{\{t<0\}}\widetilde\Psi(\xi_1,t,v)\,dt\,dv$ for a smooth
compactly supported function $\widetilde\Psi$; differentiation under the
integral sign proves the claim. Passing to polar coordinates in $\xi_1$ and
arguing as for type II, with $\nu=1$ and $a=0$, we obtain an expansion in
pure powers with exponents $2+2k=\gamma_{\widetilde C_j}+2k$, $k\ge0$.

Adding the finitely many expansions proves \eqref{eq:global_expansion} and
the assertion on the logarithmic coefficients.

Finally, by Proposition~\ref{prop:monomial_expansion}(i) and (iii), applied to
the charts of type I, $A'_\gamma=\sum_p c^{(p)}_{2k,2k'}/(\nu_D\nu_{D'}\gamma)$,
where $c^{(p)}_{2k,2k'}$ is the coefficient of $r_1^{2k}r_2^{2k'}$ in the Taylor
expansion at the origin of the angular mean $\psi$ in \eqref{eq:typeI}; charts
of types II and III contribute no logarithm. By \eqref{eq:rho_at_crossing}
the function $\rho_{W_p}$ is equal to $1$ near $p$, so near the origin $\psi$
is the angular mean of $\Theta_p=|H_p|^2$. For $r_1,r_2$ small, orthogonality
of the characters $e^{i(j\theta_1+l\theta_2)}$ gives
\[
\int_0^{2\pi}\!\!\int_0^{2\pi}\bigl|H_p(r_1e^{i\theta_1},r_2e^{i\theta_2})\bigr|^2d\theta_1\,d\theta_2
=(2\pi)^2\sum_{i,j\ge0}|h^{(p)}_{ij}|^2\,r_1^{2i}r_2^{2j},
\]
so that $c^{(p)}_{2k,2k'}=(2\pi)^2|h^{(p)}_{kk'}|^2$, which
gives~\eqref{eq:log_coefficient}.
\end{proof}

The sum in \eqref{eq:log_coefficient} does not depend on the coordinates $\xi$,
since $A'_\gamma$ is determined by $V_B$. Each term can also be computed
without normalizing $f\circ\pi$. Let $z$ be holomorphic coordinates centred at
a crossing point $p$ in which $f\circ\pi=u(z)z_1^{\nu_D}z_2^{\nu_{D'}}$ and
$\Jac\pi=q(z)z_1^{a_D}z_2^{a_{D'}}$, with $u$, $q$ units, and let $\gamma$
satisfy \eqref{eq:resonance}. Then
\begin{equation}\label{eq:h_residue}
|h^{(p)}_{kk'}|=\bigl|\,[z_1^{k}z_2^{k'}]\;q\,u^{-\gamma/2}\bigr| ,
\end{equation}
where $[z_1^kz_2^{k'}]$ denotes the coefficient of $z_1^kz_2^{k'}$. Indeed,
$\nu_D\gamma/2=a_D+1+k$ and $\nu_{D'}\gamma/2=a_{D'}+1+k'$ are integers, so
$(f\circ\pi)^{-\gamma/2}\,\pi^*(dx\wedge dy)$ is, up to a constant of modulus
one, a well-defined meromorphic $2$-form near $p$ with poles on $D\cup D'$,
and both sides of~\eqref{eq:h_residue} are the modulus of its iterated
residue at $p$, computed in the coordinates $\xi$ and $z$. In a toric chart
$q=\pm1$. Coefficients of pure powers can be negative
(Proposition~\ref{prop:two_edges}).

By Proposition~\ref{prop:global_expansion}, the hypotheses of
Proposition~\ref{prop:mellin} hold for $V_B$ with $\cG=\cG_\pi$.  For
$\varphi\in C^\infty_c(U)$ we write
$V_\varphi(\eps)=\int_{\{|f|<\eps\}}\varphi\,d\Vol$. The proof of
Proposition~\ref{prop:global_expansion} applies verbatim to $V_\varphi$, and
more generally to $\int_{\{|f\circ\pi|<\eps\}}W\,|\Jac\pi|^2\,d\Vol$ for a
smooth function $W$ with compact support on $\widetilde X$, with amplitudes
$\rho_\alpha W\Theta$ and without charts of type~III: there is an expansion
of the form \eqref{eq:global_expansion}, its exponents are candidates of
components that meet the support of $W$, and a logarithm occurs at
$\gamma$ only if two intersecting components satisfy \eqref{eq:resonance}.
The nonnegativity of the logarithmic coefficients, however, uses the special form $|H_p|^2$ of the
density of Lebesgue measure and fails for general weights, even when
$W\ge0$: for $f=xy$ and $W=1-|xy|^2$ near $0$,
Proposition~\ref{prop:monomial_expansion}(i) gives $A'_4=-\pi^2$.

\begin{proposition}
\label{prop:domain_independence}
Let $B$ be an admissible domain.
\begin{enumerate}
\item[(a)] For every $\varphi\in C_c^\infty(B)$ with $\varphi=1$ in a
neighbourhood of $0$ there are constants $c_k$ such that, for every $K\ge1$,
\[
V_B(\eps)-V_\varphi(\eps)=\sum_{k=0}^{K-1}c_k\,\eps^{2k+2}+O\bigl(\eps^{2K+2}\bigr).
\]
\item[(b)] If $B'$ is another admissible domain, then $V_B-V_{B'}$ has an
expansion of the same form. Consequently the coefficients $A'_\gamma$, and
the coefficients $A_\gamma$ with $\gamma\notin2\Z_{>0}$, are the same for
$V_B$ and $V_{B'}$, and $Z_B-Z_{B'}$ extends meromorphically to $\C$ with at
most simple poles, located at the negative integers.
\end{enumerate}
\end{proposition}

\begin{proof}
(a) Let $\mu=(\mathbf 1_B-\varphi)\,d\Vol$, so that $V_B-V_\varphi=V_\mu$.
The support of $\mu$ is contained in $\overline B\setminus\{|z|<r\}$ for some
$r>0$ and meets $C$ only along the smooth curve $C\setminus\{0\}$. We repeat
the proof of Proposition~\ref{prop:global_expansion} with the identity as
resolution: only charts of type~II, at points of $C\cap B\setminus\{0\}$, and
of type~III, at points of $C\cap\partial B$, occur, with $\nu=1$ and $a=0$. In
both cases the contribution is an expansion in pure powers $\eps^{2+2k}$, and
the remainder region, where $|f|\ge c>0$, contributes nothing for small
$\eps$. Type~III uses the transversality of $\partial B$ and $C$ at each point
of $C\cap\partial B$.

(b) Choose $\varphi\in C_c^\infty(B\cap B')$ with $\varphi=1$ near $0$; this is
possible because both domains contain the origin. By~(a), applied to $B$ and
to $B'$ with the same $\varphi$, the difference $V_B-V_{B'}$ has the stated
form. The assertions on the coefficients follow from the uniqueness of the
expansion, since only the exponents $2k+2$, without logarithm, occur in the
difference. Proposition~\ref{prop:mellin} applies to $Z_B$ and to $Z_{B'}$
separately, both being integrals against positive measures, and by
\eqref{eq:principal_part} their principal parts coincide at
$s=-\gamma/2$ for $\gamma\notin2\Z_{>0}$, while for $\gamma\in2\Z_{>0}$ the
double-pole parts coincide; so only simple poles at negative integers remain.
\end{proof}

\section{Exponents and the monodromy}
\label{sec:spectrum}

Two zeta functions are involved: a
logarithmic leading term is a double pole at $-\lct_0(f)$ of the complex zeta
function $Z_B$ (Proposition~\ref{prop:mellin}), while the Jordan block comes
from a double pole of the local topological zeta function
(Theorem~\ref{thm:veys}).

\begin{theorem}
\label{thm:leading}
Let $B$ be an admissible domain and $\lambda=\lct_0(f)$.
\begin{enumerate}
\item[(a)] Let $\pi$ be an embedded resolution, and let $m=2$ if there are
two distinct components $D,D'\in\cT$ with $\lambda_D=\lambda_{D'}=\lambda$ and
$D\cap D'\neq\varnothing$, and $m=1$ otherwise. Then there is a constant
$c>0$ such that
\[
V_B(\eps)=c\,\eps^{2\lambda}\,\Le^{\,m-1}\bigl(1+o(1)\bigr),\qquad\eps\to0^+ .
\]
If $m=2$, then $c=A'_{2\lambda}$ is given by \eqref{eq:log_coefficient}
with $k=k'=0$, where $|h^{(p)}_{00}|^2=\Theta_p(p)>0$.
\item[(b)] Assume that $C$ is singular at $0$ and is not an ordinary double
point. The leading term of $V_B$ is logarithmic if and only if at least two
components of the minimal embedded resolution compute $\lambda$. In that
case $\lambda=1/N$ for an integer $N\ge2$, the polynomial $b_f(s)$ is
divisible by $(s+1/N)^2$, and $M_1$ has a Jordan block of size $2$ for an
eigenvalue $e^{\pm2\pi i/N}$.
\end{enumerate}
\end{theorem}

\begin{proof}
(a) We use the cover, the partition of unity and the local expansions of the
proof of Proposition~\ref{prop:global_expansion}. Put $\gamma=2\lambda$; by
\eqref{eq:lct} this is the smallest element of $\cG_\pi$, and
$\gamma_D+2k/\nu_D=\gamma$ forces $k=0$ and $\gamma_D=\gamma$. All amplitudes
$\Psi=\rho_\alpha\Theta$ are nonnegative.

Consider a chart of type I at a crossing point $p\in D_1\cap D_2$. If
$\gamma_{D_1}$ and $\gamma_{D_2}$ are both larger than $\gamma$, its
contribution is $o(\eps^{\gamma})$. If
$\gamma_{D_1}=\gamma<\gamma_{D_2}$, there is no logarithm at the exponent
$\gamma$ and, by Proposition~\ref{prop:monomial_expansion}(ii), the
coefficient of $\eps^\gamma$ is
\begin{equation}\label{eq:positive_coefficient}
\frac{1}{2a_1+2}\int_0^{\delta_p}\psi(0,r_2)\,r_2^{\,\nu_2(\gamma_{D_2}-\gamma)-1}\,dr_2\ \ge0 ,
\end{equation}
and symmetrically if $\gamma_{D_2}=\gamma<\gamma_{D_1}$. If
$\gamma_{D_1}=\gamma_{D_2}=\gamma$, the contribution is
$(A+A'\Le)\eps^{\gamma}+o(\eps^\gamma)$ with
$A'=\psi(0,0)/(\nu_1\nu_2\gamma)=(2\pi)^2\Theta(p)/(\nu_1\nu_2\gamma)>0$, by
Proposition~\ref{prop:monomial_expansion}(i) and
\eqref{eq:rho_at_crossing}.
A chart of type II or III along a component $D$ contributes
$o(\eps^\gamma)$ if $\gamma_D>\gamma$, and
$\varphi(0)\eps^{\gamma}/(2a_D+2)+o(\eps^\gamma)$ with $\varphi(0)\ge0$ if
$\gamma_D=\gamma$.

If $m=2$, the coefficient of $\eps^{\gamma}\Le$ in $V_B$ is the sum of the
positive numbers $A'$ over the crossing points of pairs of components with
$\lambda_D=\lambda_{D'}=\lambda$, which gives the statement.

If $m=1$, no chart contributes a logarithm at the exponent $\gamma$, and the
coefficient $c=A_\gamma$ is a sum of nonnegative numbers. It remains to show
that one of them is positive. Let $D\in\cT$ with $\lambda_D=\lambda$ and let
$p_0\in D\cap\pi^{-1}(B)$ be a point which is not a crossing point. Some
function $\rho_\alpha$ of the partition of unity is positive at $p_0$. If
$W_\alpha$ is of type II or III, then
$\varphi(0)$ is the integral over $D\cap W_\alpha$ of the nonnegative
continuous function $2\pi\Psi(0,\cdot)$, which is positive at $p_0$; hence
$\varphi(0)>0$. If $W_\alpha$ is of type I, with $D=D_1$ say, then
$\gamma_{D_2}>\gamma$ because $m=1$, and the integrand in
\eqref{eq:positive_coefficient} is nonnegative, continuous and positive at
$r_2=|\xi_2(p_0)|>0$; hence that coefficient is positive.

(b) Apply (a) to the minimal embedded resolution. If a single component
computes $\lambda$, then $m=1$. If there are at least two, then by
Theorem~\ref{thm:veys}(a) they form a chain, two consecutive components of
which intersect; hence $m=2$, and Theorem~\ref{thm:veys}(b) gives
$\lambda=1/N$, the double root of $b_f$, and a Jordan block of size $2$ for
the eigenvalue $e^{-2\pi i/N}$ on $H^1(F;\C)$; by Section~\ref{sec:setting}, $M_1$ has a Jordan block of
size $2$ for an eigenvalue $e^{\pm2\pi i/N}$.
\end{proof}

Hence if $C$ is singular, not an ordinary double point, and $M_1$ is
semisimple (as for irreducible germs~\cite{Le1972} and weighted homogeneous
ones), the leading term has no logarithm.

\begin{example}[Two transverse cusps]
\label{ex:two_cusps}
Let $f=(y^2-x^3)(x^2-y^3)$. Its minimal embedded resolution blows up the
origin, creating $E_1$ with $(\nu_1,a_1)=(4,1)$, and then performs over each
branch the last two blow-ups for a cusp, creating $E_2,E_3$ and $E_2',E_3'$
with $(\nu,a)=(5,2)$ and $(10,4)$. The exceptional dual graph is the chain
$E_2-E_3-E_1-E_3'-E_2'$, with $\widetilde C_1$ on $E_3$ and $\widetilde C_2$
on $E_3'$. Thus $\lct_0(f)=\frac12$ is computed by the chain $E_3-E_1-E_3'$,
and $m=2$. At $E_1\cap E_3$ there are coordinates $(u,v)$ with
$E_3=\{u=0\}$, $E_1=\{v=0\}$, $f\circ\pi=u^{10}v^4U$, $|U(0,0)|=1$ and
$\Jac\pi=\pm u^4v$, so $|h_{00}|^2=1$ and this crossing contributes
$(2\pi)^2/40$ to \eqref{eq:log_coefficient}; so does $E_1\cap E_3'$, by
symmetry. Since the next element of $\cG_\pi$ is $\frac65$, for every
admissible domain $B$,
$V_B(\eps)=\frac{\pi^2}{5}\,\eps\,\Le+A_1\,\eps+O(\eps^{6/5}\Le)$.
By \eqref{eq:zeta_ds}, with $(d_i,s_i)=(2,0)$ for $E_1$, $(1,0)$ for $E_2,E_2'$
and $(2,1)$ for $E_3,E_3'$, one gets $\Delta_1(t)=(1-t)(1+t^5)^2$: the
eigenvalue $-1=e^{-2\pi i/N}$, $N=2$, of the Jordan block of
Theorem~\ref{thm:leading}(b) is a double root of $\Delta_1$.
\end{example}

The contribution of a single chart to $A_\gamma$ depends on the cover and
the partition of unity; only the sum is meaningful, and for
$\gamma>2\lct_0(f)$ it may vanish.

\begin{definition}
\label{def:spectrum}
The \emph{volumetric spectrum} of $f$ on the admissible domain $B$ is the set
$\mathcal S(f;B)$ of exponents $\gamma$ such that
$(A_\gamma,A'_\gamma)\neq(0,0)$ in the expansion
\eqref{eq:global_expansion} of $V_B$.
\end{definition}

The set $\mathcal S(f;B)$ depends only on $V_B$. It is contained in
$\cG_\pi$ for every embedded resolution, has minimum $2\lct_0(f)$, consists of
the $\gamma$ with $-\gamma/2$ a pole of $Z_B$, and, outside $2\Z_{>0}$, does
not depend on $B$ (Propositions~\ref{prop:global_expansion},
\ref{prop:mellin}, \ref{prop:domain_independence} and
Theorem~\ref{thm:leading}). The next result restricts it by invariants of
$f$.

\begin{proposition}
\label{thm:test}
Let $B$ be an admissible domain and let $\gamma\in\mathcal S(f;B)$.
\begin{enumerate}
\item[(a)] $\gamma=2(\alpha+k)$ with $b_f(-\alpha)=0$ and $k\in\Z_{\ge0}$.
\item[(b)] If $\gamma\notin2\Z$, then $e^{i\pi\gamma}$ is an eigenvalue of
the monodromy $M_1$. If moreover $\pi$ has $r\ge1$ exceptional components
and $n\ge2$ is the order of the root of unity $e^{i\pi\gamma}$, then
\[
m_n:=\sum_{i:\ n\mid\nu_i}\bigl(d_i+s_i-2\bigr)\ge1 ,
\]
and $m_n$ is the multiplicity of $e^{i\pi\gamma}$ as a root of $\Delta_1$.
\end{enumerate}
Consequently, a candidate $\gamma\in\cG_\pi\setminus2\Z$ with $m_n=0$ does
not belong to $\mathcal S(f;B)$.
\end{proposition}

\begin{proof}
Let $U_0$ be a neighbourhood of $0$ on which the functional equation of
$b_f$ holds. Choose $\varphi$ with compact support in $B\cap U_0$,
$0\le\varphi\le1$, and $\varphi\equiv1$ near $0$.
Then $Z_B=Z_\varphi+Z_\mu$, where $\mu=(1-\varphi)\,d\Vol$ on $B$. By
Theorem~\ref{thm:bernstein}(a), the poles of $Z_\varphi$ are of the form
$-\alpha-k$ with $b_f(-\alpha)=0$ and $k\in\Z_{\ge0}$. By
Proposition~\ref{prop:domain_independence}(a), $V_\mu=V_B-V_\varphi$ has an
expansion in the pure powers $\eps^{2+2k}$, $k\ge0$, and by
Proposition~\ref{prop:mellin} the function $Z_\mu$ has at most simple poles,
located at the integers $-1-k$. Since $b_f(-1)=0$, all poles of $Z_B$ are of
the form $-\alpha-k$ with $b_f(-\alpha)=0$, and (a) follows from
Proposition~\ref{prop:mellin}.

For (b), write $\gamma=2(\alpha+k)$ as in (a), so that
$e^{i\pi\gamma}=e^{2\pi i\alpha}$. If $\alpha$ is an integer then
$\gamma\in2\Z$. Otherwise $-\alpha$ is a root of the reduced polynomial
$b_f(s)/(s+1)$, and by Theorem~\ref{thm:bernstein}(b) the number
$e^{-2\pi i\alpha}$ is an eigenvalue of the monodromy on $H^1(F;\C)$. The
eigenvalues of $M_1$ are roots of unity and, since $M_1$ is defined over $\Z$,
they form a set stable under complex conjugation, which here coincides with
inversion; by Section~\ref{sec:setting}, this set contains $\eta:=e^{2\pi i\alpha}=e^{i\pi\gamma}$. Write
$1-t^{\nu}=-\prod_{e\mid\nu}\Phi_e(t)$, with $\Phi_e$ the cyclotomic
polynomials. By \eqref{eq:zeta_ds}, the multiplicity of $\Phi_n$ in
$\Delta_1$ is $m_n$ for $n\ge2$; since $\Delta_1$ is a polynomial, $m_n\ge0$,
and every primitive $n$-th root of unity is a root of $\Delta_1$ of
multiplicity $m_n$. Since $\eta$ is an eigenvalue of $M_1$, $\eta^{-1}$, which
is also a primitive $n$-th root of unity, is a root of
$\Delta_1(t)=\det(I-t\,M_1)$; hence $m_n\ge1$. The last assertion is the
contrapositive.
\end{proof}

For weighted homogeneous germs the whole expansion on a quasi-homogeneous
domain follows from a radial integration.

Let $\varpi=(\varpi_1,\varpi_2)$ be a pair of positive integers and let $f\in\C[x,y]$ be
weighted homogeneous of degree $d$:
$f(t^{\varpi_1}x,t^{\varpi_2}y)=t^d f(x,y)$ for $t\in\C$.
Assume that $f$ is reduced, so that $0$ is the only singular point of
$C=f^{-1}(0)$, and put $|\varpi|=\varpi_1+\varpi_2$ and $\kappa=|\varpi|/d$. We write
$t\cdot(x,y)=(t^{\varpi_1}x,t^{\varpi_2}y)$ for $t>0$. Let
$\rho\colon\C^2\setminus\{0\}\to(0,\infty)$ be a smooth function with
$\rho(t\cdot z)=t\,\rho(z)$, for instance
$\rho=(|x|^{2\varpi_2}+|y|^{2\varpi_1})^{1/(2\varpi_1\varpi_2)}$, and let
\[
D_\delta=\{\rho<\delta\}\cup\{0\},\qquad\Sigma=\{\rho=1\}.
\]
The map $(t,\theta)\mapsto t\cdot\theta$ is a diffeomorphism from
$(0,\infty)\times\Sigma$ onto $\C^2\setminus\{0\}$. Since $z\mapsto t\cdot z$
multiplies Lebesgue measure by $t^{2|\varpi|}$, there is a smooth positive measure
$S$ on the compact hypersurface $\Sigma$ such that
\begin{equation}\label{eq:polar_qh}
d\Vol=t^{\,2|\varpi|-1}\,dt\,dS(\theta).
\end{equation}
The generator of the flow $z\mapsto t\cdot z$ is tangent to $C$, which is
stable under it, and transverse to $\Sigma$. Hence $D_\delta$ is admissible,
and $f|_\Sigma$ is a submersion along the compact curve $C\cap\Sigma$, so
$(f|_\Sigma)_*S$ has, in a disc $\{|u|<\eta_0\}$, a smooth density $g$
with $g(0)>0$. Its angular mean $\bar g(r)$ is even, with Taylor expansion
$\sum_{k\ge0}g_kr^{2k}$, $g_0=g(0)$.

\begin{proposition}
\label{prop:qh}
Assume $\kappa<1$.
\begin{enumerate}
\item[(a)] As $\eps\to0^+$,
\[
V_{D_\delta}(\eps)\ \sim\ A\,\eps^{2\kappa}+\sum_{k\ge0}B_k\,\eps^{2k+2},
\qquad
A=\frac{1}{2|\varpi|}\int_\Sigma|f|^{-2\kappa}\,dS>0 ,
\]
with constants $B_k$. In particular there are no logarithmic terms, and
$\lct_0(f)=\kappa=(\varpi_1+\varpi_2)/d$.
\item[(b)] For every admissible domain $B$, the coefficient $A_{2\kappa}$ in
the expansion of $V_B$ is $A$, $V_B$ has no logarithmic term, and
$\mathcal S(f;B)\setminus2\Z_{>0}=\{2\kappa\}$.
\end{enumerate}
\end{proposition}

\begin{proof}
(a) By \eqref{eq:polar_qh} and $|f(t\cdot\theta)|=t^d|f(\theta)|$,
\[
V_{D_\delta}(\eps)=\int_\Sigma\int_0^{\delta}\mathbf 1_{\{t^d|f(\theta)|<\eps\}}\,t^{2|\varpi|-1}\,dt\,dS(\theta)
=\frac{1}{2|\varpi|}\int_\Sigma\min\Bigl(\delta,\Bigl(\frac{\eps}{|f(\theta)|}\Bigr)^{1/d}\Bigr)^{2|\varpi|}dS(\theta).
\]
Put $\eta=\eps\,\delta^{-d}$. The minimum equals $\delta$ exactly when
$|f(\theta)|\le\eta$, so
\[
V_{D_\delta}(\eps)=\frac{1}{2|\varpi|}\Bigl[\delta^{2|\varpi|}\,S\{|f|\le\eta\}
+\eps^{2\kappa}\int_{\{|f|>\eta\}}|f|^{-2\kappa}\,dS\Bigr].
\]
For $\eta<\eta_0$, by the definition of $g$,
\[
S\{|f|\le\eta\}=2\pi\int_0^{\eta}\bar g(r)\,r\,dr,\qquad
\int_{\{|f|\le\eta\}}|f|^{-2\kappa}\,dS=2\pi\int_0^{\eta}\bar g(r)\,r^{1-2\kappa}\,dr .
\]
Since $\kappa<1$ the second integral converges; hence
$A_0:=\int_\Sigma|f|^{-2\kappa}dS$ is finite, and positive. Inserting the
Taylor expansion of $\bar g$ and using
$\eps^{2\kappa}=\eta^{2\kappa}\delta^{2|\varpi|}$ we find, for every $K\ge1$,
\[
V_{D_\delta}(\eps)=\frac{\delta^{2|\varpi|}}{2|\varpi|}\Bigl[A_0\,\eta^{2\kappa}
+\sum_{k<K}\pi g_k\Bigl(\frac{1}{k+1}-\frac{1}{k+1-\kappa}\Bigr)\eta^{2k+2}\Bigr]
+O\bigl(\eps^{2K+2}\bigr).
\]
Substituting $\eta=\eps\delta^{-d}$ and using $2|\varpi|=2\kappa d$ gives the
stated expansion and the value of $A$. Since $2\kappa<2$,
Theorem~\ref{thm:leading} gives $\lct_0(f)=\kappa$.

(b) The quasi-homogeneous domain $D_\delta$ is admissible, and
$2\kappa\in(0,2)$ is not an even integer. Apply
Proposition~\ref{prop:domain_independence}(b) and part~(a).
\end{proof}

The value $\lct_0(f)=(\varpi_1+\varpi_2)/d$ is classical~\cite{Kollar1997}.

\begin{example}[The cusp $x^2-y^3$]
\label{ex:cusp}
Let $f=x^2-y^3$, the $A_2$
singularity, with Milnor number $\mu(f)=2$. Its minimal embedded resolution
is classical~\cite{CasasAlvero2000,Wall}: three blow-ups create $E_1,E_2,E_3$
with $(\nu_i,a_i)=(2,1),(3,2),(6,4)$, hence $\gamma_i=2,2,\frac53$ and
$(d_i,s_i)=(1,0),(1,0),(2,1)$. The strict transform meets the rupture component $E_3$. Formula
\eqref{eq:zeta_ds} gives $\Delta_1(t)=1-t+t^2$, and
$\cG_\pi=\{\tfrac53,2,\tfrac73,\tfrac83,3,\dots\}$. By
Proposition~\ref{prop:qh}(b), on every admissible domain $B$,
$\mathcal S(f;B)\setminus2\Z_{>0}=\{\tfrac53\}$, with no logarithm. In particular
$\tfrac73$ is absent on every admissible domain, although it passes the
monodromy test of Proposition~\ref{thm:test}(b), since $e^{7\pi i/3}=e^{i\pi/3}$
is a root of $\Delta_1=1-t+t^2$.
\end{example}

\begin{remark}
\label{rem:literature}
Results on poles of $\int|f|^{2s}\varphi$ for smooth test functions transfer
to $V_B$ in one direction only. If $-\gamma/2$, with $\gamma\notin2\Z_{>0}$,
is a pole for \emph{no} test function, then $\gamma\notin\mathcal S(f;B)$:
by Propositions~\ref{prop:domain_independence}(a) and~\ref{prop:mellin},
$Z_B$ differs from $Z_\varphi$, for $\varphi=1$ near $0$, by a function whose
poles lie at negative integers. If it is a pole for \emph{some} test
function, it may still be absent from $V_B$, whose density is fixed: the
corresponding residue may vanish. Deciding occurrence requires computing that
residue, as in Section~\ref{sec:binomial}.
\end{remark}

\section{Coefficients}
\label{sec:binomial}

\begin{proposition}[The volume is not an analytic invariant]
\label{prop:node_unit}
For $c\in\C$ let $f_c=xy(1+cxy)$. Every $f_c$ is analytically
right-equivalent to $xy$, and on every admissible domain $B$ the volume
$V_B(\eps)=\Vol(B\cap\{|f_c|<\eps\})$ has the logarithmic coefficients
\[
A'_{2k+2}=\frac{2\pi^2}{k+1}\binom{2k}{k}^{2}|c|^{2k}\qquad(k\ge0).
\]
In particular, for $c\neq0$ there is a positive logarithmic term at every
exponent $2k+2$, while for $c=0$ the only logarithmic term is
$2\pi^2\eps^2\Le$.
\end{proposition}

\begin{proof}
For every $c$ the germ is an ordinary double point, with the identity as
resolution and one crossing point. In the coordinates $u=x(1+cxy)$, $v=y$ one has $f_c=uv$,
and solving $cvx^2+x-u=0$ gives $\partial x/\partial u=(1+4cuv)^{-1/2}$, so
\[
dx\wedge dy=(1+4cuv)^{-1/2}\,du\wedge dv
=\Bigl(\sum_{k\ge0}(-1)^k\tbinom{2k}{k}c^k(uv)^k\Bigr)du\wedge dv .
\]
Thus $h_{kk}=(-1)^k\binom{2k}{k}c^k$ and $h_{kk'}=0$ for $k\neq k'$. Both
branches have $\nu=1$, $a=0$ and $\gamma=2$, so $\gamma=2+2k$ is resonant
exactly for the pair $(k,k)$, and Proposition~\ref{prop:global_expansion} gives, on
every admissible domain,
\[
A'_{2k+2}=\frac{(2\pi)^2}{2k+2}\binom{2k}{k}^{2}|c|^{2k}
=\frac{2\pi^2}{k+1}\binom{2k}{k}^{2}|c|^{2k}\qquad(k\ge0).
\]
The map $(x,y)\mapsto(u,v)$ is a local biholomorphism, so $f_c$ is
right-equivalent to $uv$.
\end{proof}

Multiplying the equation by a unit changes neither the curve, nor the
resolution graph, nor the monodromy; it changes the Jacobian factor
$h_{kk'}$ of the normalized coordinates, and with it the subdominant
logarithms of the volume.

We now compute coefficients of pure powers, by the method of
Lichtin~\cite{Lichtin1989} and Blanco~\cite{Blanco2019}: the residue of the
complex power at a candidate attached to an exceptional component $E$ is a
regularized integral along $E$ \cite[Prop.~5.4 and Rem.~5.6]{Blanco2019},
and the integrals that occur are complex Beta integrals; Blanco also shows
that shifted candidates of rupture components can be poles
\cite[Thms.~6.7 and 6.8, Ex.~2]{Blanco2019}. Through
Proposition~\ref{prop:domain_independence}(a) and
Remark~\ref{rem:literature}, the residues give the coefficients of the
Lebesgue volume $V_B$ on every admissible domain.

We write the complex power as $|f|^{-2\sigma}$, with $\sigma=-s$: for an admissible domain $B$ and $\varphi\in C^\infty_c(B)$, $\varphi\ge0$, we put
$Z^-_\varphi(\sigma):=\int|f|^{-2\sigma}\varphi\,d\Vol=Z_\varphi(-\sigma)$,
whose candidate poles are the positive numbers $\gamma/2$,
$\gamma\in\cG_\pi$. By Proposition~\ref{prop:mellin}, if $\sigma_*=\gamma/2$
is a simple pole of $Z^-_\varphi$ with residue $R$, then the coefficient
of $\eps^{\gamma}$ in $V_\varphi(\eps)=\int_{\{|f|<\eps\}}\varphi\,d\Vol$
is
\begin{equation}\label{eq:res_to_coef}
A_\gamma=-\frac{R}{\sigma_*}.
\end{equation}

Let $\Gamma$ be Euler's Gamma function. We write
\[
\mathrm G(z)=\frac{\Gamma(z)}{\Gamma(1-z)}=\frac{\Gamma(z)^2\sin(\pi z)}{\pi},
\]
the second expression by the reflection formula
$\Gamma(z)\Gamma(1-z)=\pi/\sin(\pi z)$. Thus $\mathrm G$ has simple poles at
$-\Z_{\ge0}$, simple zeros at $\Z_{>0}$, and is finite and non-zero
elsewhere; for real $z\notin\Z$ its sign is that of $\sin(\pi z)$, so
$\mathrm G(z)>0$ for $0<z<1$ and $\mathrm G(z)<0$ for $-1<z<0$.
The complex Beta integral is, for $\operatorname{Re}\alpha>0$,
$\operatorname{Re}\beta>0$ and
$\operatorname{Re}(\alpha+\beta)<1$~\cite[Prop.~5.9]{Blanco2019},
\begin{equation}\label{eq:beta}
\int_\C|z|^{2\alpha-2}|1+z|^{2\beta-2}\,d\Vol(z)=\pi\,\mathrm G(\alpha)\,\mathrm G(\beta)\,\mathrm G(1-\alpha-\beta).
\end{equation}

For $\mu_0\in\C\setminus(-1-\Z_{\ge0})$ and
$g\in C^\infty_c(\C)$ put
\[
\operatorname{fp}(\mu_0;g):=\int_\C|t|^{2\mu_0}\Bigl(g(t)-\mathbf 1_{\{|t|<1\}}\sum_{j+l<2J}g_{jl}\,t^j\bar t^{\,l}\Bigr)d\Vol(t)
+\pi\sum_{j<J}\frac{g_{jj}}{\mu_0+j+1},\qquad g_{jl}=\frac{\partial_t^j\partial_{\bar t}^lg(0)}{j!\,l!},
\]
where $J$ is an integer with $\operatorname{Re}\mu_0+J>-1$.

\begin{lemma}
\label{lem:finite_part}
\begin{enumerate}
\item[(a)] The number $\operatorname{fp}(\mu_0;g)$ does not depend on $J$.
Let $\Lambda\subset\C^k$ be a connected open set, $\mu$ a holomorphic
function on $\Lambda$, and $g_\lambda(t)$ a function, smooth in
$(t,\lambda)$, holomorphic in $\lambda$ and supported in $\{|t|\le r\}$ for
a fixed $r$. If $\Lambda_1=\{\lambda:\operatorname{Re}\mu(\lambda)>-1\}$ is
not empty, then $\lambda\mapsto\int_\C|t|^{2\mu(\lambda)}g_\lambda(t)\,d\Vol(t)$,
$\lambda\in\Lambda_1$, extends holomorphically to
$\Lambda^*=\{\lambda\in\Lambda:\mu(\lambda)\notin-1-\Z_{\ge0}\}$, and its
value at $\lambda\in\Lambda^*$ is $\operatorname{fp}(\mu(\lambda);g_\lambda)$.
In particular this value depends only on $\mu(\lambda)$ and on $g_\lambda$.
\item[(b)] Let $a\ge0$, $\nu\ge1$ and $q\ge0$ be integers,
$\sigma_q=(a+1+q)/\nu$, and $\mu(\sigma)=\ell_0-\ell_1\sigma$ with integers $\ell_0,\ell_1\ge0$ and
$\mu(\sigma_q)\notin-1-\Z_{\ge0}$. Let $K_\sigma(m,n)$ be smooth in
$(m,n,\sigma)\in\C^3$, holomorphic in $\sigma$, and supported in a fixed
compact subset of $\C^2$. Then
\[
I(\sigma)=\int_{\C^2}|m|^{2\mu(\sigma)}|n|^{2(a-\nu\sigma)}K_\sigma(m,n)\,d\Vol(m)\,d\Vol(n),
\]
defined for $\operatorname{Re}\sigma$ sufficiently negative, extends
meromorphically to $\C$. The function
$T(\sigma,n)=\operatorname{fp}\bigl(\mu(\sigma);K_\sigma(\cdot,n)\bigr)$, the
continued integral over the fibre $\C\times\{n\}$, is smooth in $n$ and
holomorphic in $\sigma$ near $\sigma_q$, and $I$ has at most a simple pole at $\sigma_q$,
with residue
\[
-\frac{\pi}{\nu}\,\frac{\partial_n^q\partial_{\bar n}^qT(\sigma_q,0)}{(q!)^2}.
\]
\end{enumerate}
\end{lemma}

\begin{proof}
(a) Raising $J$ by one adds to the first integral the terms with
$j+l\in\{2J,2J+1\}$, integrated over $\{|t|<1\}$; in polar coordinates only
$j=l=J$ survives, and it contributes $-\pi g_{JJ}/(\mu_0+J+1)$, which the
second sum compensates. The first integral converges because the bracket is
$O(|t|^{2J})$ at $0$. For $\operatorname{Re}\mu_0>-1$ one may take $J=0$, so
that $\operatorname{fp}(\mu_0;g)=\int|t|^{2\mu_0}g$. The function
$\lambda\mapsto\operatorname{fp}(\mu(\lambda);g_\lambda)$ is holomorphic on
$\Lambda^*$, by differentiation under the integral sign with $J$ fixed
locally, and it coincides with the integral on $\Lambda_1$. Since
$\Lambda^*$ is $\Lambda$ minus a locally finite union of analytic
hypersurfaces, it is connected, and the extension follows.

(b) By (a), with $\Lambda=\C$, the function $T(\sigma,n)$ is meromorphic in
$\sigma$, with poles only where $\mu(\sigma)\in-1-\Z_{\ge0}$, hence
holomorphic near $\sigma_q$; it is smooth in $n$, by differentiation under the
integral sign in the definition of $\operatorname{fp}$, and supported in a
fixed disc. For $\operatorname{Re}\sigma$ sufficiently negative, Fubini's
theorem gives $I(\sigma)=\int|n|^{2(a-\nu\sigma)}T(\sigma,n)\,d\Vol(n)$. Put
$T_{jl}(\sigma)=\partial_n^j\partial_{\bar n}^lT(\sigma,0)/(j!\,l!)$. As in
(a), for every integer $J$,
\[
I(\sigma)=\int_\C|n|^{2(a-\nu\sigma)}\Bigl(T(\sigma,n)-\mathbf 1_{\{|n|<1\}}\sum_{j+l<2J}T_{jl}(\sigma)\,n^j\bar n^{\,l}\Bigr)d\Vol(n)
+\pi\sum_{j<J}\frac{T_{jj}(\sigma)}{a+1+j-\nu\sigma},
\]
and the right-hand side is meromorphic on
$\{\operatorname{Re}(a-\nu\sigma)+J>-1\}$; these half-planes exhaust $\C$.
Near $\sigma_q$ the integral is holomorphic, and in the sum only the term $j=q$ has a
pole at $\sigma_q$; it is simple, with residue $-\pi T_{qq}(\sigma_q)/\nu$. ($I$ may have other poles, where $\mu(\sigma)\in-1-\Z_{\ge0}$.)
\end{proof}

Let $f=\sum_vc_vx^v\in\C\{x,y\}$, where $x^v=x^iy^j$ for $v=(i,j)$, be
reduced and Newton non-degenerate, with Newton polygon $\mathcal N(f)$,
and let $\Sigma$ be a regular fan refining the dual fan of $\mathcal N(f)$.
The associated toric modification $\pi$ is an embedded resolution of $C$
near $0$~\cite{Varchenko1976}, \cite[\S8]{AGZV2}; in dimension two it is
a composition of point blow-ups, so the results of the previous sections
apply to it. For a ray $u=(u_1,u_2)$ of $\Sigma$ the toric divisor $E_u$ has
$\nu_u=\min_{v\in\mathcal N(f)}\langle u,v\rangle$ and $a_u+1=u_1+u_2$, and it
is a component of the total transform if and only if $\nu_u>0$.

Let $e$ be a compact edge of $\mathcal N(f)$, with primitive inward
normal $w$, lattice length $L$ and end points $v_0,v_1$, and assume that
$f$ is \emph{binomial along $e$}:
$\operatorname{supp}(f)\cap e=\{v_0,v_1\}$. Put $E:=E_w$, $\nu:=\nu_w$,
$a:=a_w$, and let $w_-,w_+$ be the two rays of $\Sigma$ adjacent to $w$,
so that $w_-+w_+={\mathfrak e}\,w$ with ${\mathfrak e}=-E^2\ge1$. We label the end points so that
$\langle w_-,v_1-v_0\rangle=L$; then $w_-$ attains its minimum on
$\mathcal N(f)$ at $v_0$ and $w_+$ at $v_1$. Write $\nu_\pm:=\nu_{w_\pm}$
and $a_\pm:=a_{w_\pm}$. For $q\in\{0,1\}$ put $\sigma_q:=(a+1+q)/\nu$ and
$\gamma_q:=2\sigma_q=\gamma_E+2q/\nu$.
For $q=1$ we assume that $\operatorname{supp}(f)\cap\{\langle w,\cdot\rangle=\nu+1\}$
is a single point $v'$, with coefficient $c'$, and we set
$\delta_\pm:=\langle w_\pm,v'\rangle-\nu_\pm\ge0$. For $q=0$ we set
$\delta_\pm:=0$. Define
\begin{equation}\label{eq:taus}
\tau^-_q:=\frac{a_-+1-\nu_-\sigma_q+\delta_-}{L},\qquad
\tau^0_q:=1-q-\sigma_q,\qquad
\tau^+_q:=\frac{a_++1-\nu_+\sigma_q+\delta_+}{L}.
\end{equation}
We say that $\gamma_q$ is \emph{non-resonant} (for $\Sigma$) if it is not a
candidate of any component of the total transform of the toric resolution
defined by $\Sigma$ other than $E$, that is,
$\gamma_q\notin\{\gamma_D+2k/\nu_D:k\ge0\}$ for every $D\in\cT$, $D\ne E$.
The numbers $\tau^\pm_q$ do not depend on $\Sigma$: a ray adjacent to $w$ on
the side of $w_-$ in another regular fan has the form $w_-+kw$ with
$k\in\Z$, and replacing $w_-$ by $w_-+kw$ adds $k(a+1)$, $k\nu$ and $kq$ to
$a_-+1$, $\nu_-$ and $\delta_-$, hence $k(a+1+q-\nu \sigma_q)=0$ to
$L\tau^-_q$; similarly for $\tau^+_q$. Since the coefficient of
$\eps^{\gamma_q}$ is determined by $V_B$, the theorem below applies as soon
as $\gamma_q$ is non-resonant for one regular fan.

\begin{theorem}
\label{thm:binomial}
Let $q\in\{0,1\}$, assume that $\gamma_q$ is non-resonant, and let $B$ be an
admissible domain. Then $\gamma_q\in\mathcal S(f;B)$ if and only if neither
$\tau^-_q$ nor $\tau^+_q$ is a positive integer. More precisely, the
coefficient of $\eps^{\gamma_q}$ in the expansion of $V_B$ carries no
logarithm, its sign is that of
$\mathrm G(\tau^-_q)\mathrm G(\tau^0_q)\mathrm G(\tau^+_q)$, and it is given
as follows.
\begin{enumerate}
\item[(i)] for $q=0$,
\[
A_{\gamma_0}=\frac{\pi^2}{L(a+1)}\,|c_{v_0}|^{-2\sigma_0}\Bigl|\frac{c_{v_0}}{c_{v_1}}\Bigr|^{2\tau^-_0}
\mathrm G(\tau^-_0)\,\mathrm G(\tau^0_0)\,\mathrm G(\tau^+_0);
\]
\item[(ii)] for $q=1$,
\[
A_{\gamma_1}=\frac{\pi^2\sigma_1^2\,|c'|^2}{L(a+2)}\,|c_{v_0}|^{-2\sigma_1-2}\Bigl|\frac{c_{v_0}}{c_{v_1}}\Bigr|^{2\tau^-_1}
\mathrm G(\tau^-_1)\,\mathrm G(\tau^0_1)\,\mathrm G(\tau^+_1).
\]
\end{enumerate}
\end{theorem}

The proof shows that $\gamma_q\notin2\Z$, $\tau^-_q+\tau^0_q+\tau^+_q=1$,
$\tau^\pm_q\notin-\Z_{\ge0}$ and $\tau^0_q\notin\Z$, so the right-hand sides
are finite.

\begin{proof}
We localize the residue at $\sigma_q$ near $E$ and split it into pieces along
$E$, as in \cite[\S5]{Blanco2019}; Lemma~\ref{lem:finite_part} expresses each
piece as a finite part of a density on $E$; the substitution
$z=(c_{v_1}/c_{v_0})\alpha^L$ then identifies their sum with a complex Beta
integral. 

\emph{The identity $\tau^-_q+\tau^0_q+\tau^+_q=1$.} Let $\mathbf v:=(v_1-v_0)/L$,
so that $\langle w,\mathbf v\rangle=0$, $\langle w_-,\mathbf v\rangle=1$ and
$\langle w_+,\mathbf v\rangle=-1$. Then $(a_-+1)+(a_++1)={\mathfrak e}(a+1)$ and
$\nu_-+\nu_+=\langle w_-+w_+,v_0\rangle+\langle w_+,v_1-v_0\rangle={\mathfrak e}\nu-L$.
For $q=1$, since $\langle w,v'\rangle=\nu+1$,
$\delta_-+\delta_+={\mathfrak e}(\nu+1)-(\nu_-+\nu_+)={\mathfrak e}+L$. Hence
$L(\tau^-_q+\tau^+_q)={\mathfrak e}(a+1)-({\mathfrak e}\nu-L)\sigma_q+q({\mathfrak e}+L)=L(\sigma_q+q)$, using
$\nu \sigma_q=a+1+q$.

\emph{Charts.} The chart of the cone $\langle w_-,w\rangle$ has
coordinates $(\alpha,\beta)$ with $x=\alpha^{a'}\beta^{w_1}$,
$y=\alpha^{b'}\beta^{w_2}$, where $w_-=(a',b')$ and $w=(w_1,w_2)$; there
$E=\{\beta=0\}$ and $E_{w_-}=\{\alpha=0\}$. Since
$x^v=\alpha^{\langle w_-,v\rangle}\beta^{\langle w,v\rangle}$,
\[
f\circ\pi=\beta^\nu\alpha^{\nu_-}\,U(\alpha,\beta),\qquad
U(\alpha,0)=c_{v_0}+c_{v_1}\alpha^L,\qquad
\partial_\beta U(\alpha,0)=\sum_{\langle w,m\rangle=\nu+1}c_m\,\alpha^{\langle w_-,m\rangle-\nu_-},
\]
and
$|\Jac\pi|^2=|\alpha|^{2a_-}|\beta|^{2a}$. For $q=0$ only $U(\alpha,0)$ is
used, so the formula of part~(i) needs no hypothesis on the level $\nu+1$,
which may carry several monomials. For $q=1$ the hypothesis reduces
the sum to the single term $c'\alpha^{\delta_-}$. This chart covers
$E\setminus\{p_+\}$, where $p_\pm:=E\cap E_{w_\pm}$. Near $p_+$ we use the
chart of $\langle w,w_+\rangle$, with coordinates $(\tilde u,v)$,
$E=\{v=0\}$ and $E_{w_+}=\{\tilde u=0\}$; since $w_+={\mathfrak e}\,w-w_-$, the change of
charts is $\alpha=\tilde u^{-1}$, $\beta=\tilde u^{{\mathfrak e}}v$. By non-degeneracy
and the binomial hypothesis, the strict transform meets $E$ transversally
at the $L$ distinct roots of $U(\alpha,0)$, and $E$ meets no other
component of the total transform.

\emph{Localization.} Take $\varphi$ as above, constant near $0$, so that
$\varphi\circ\pi=\varphi(0)$ near $E$. By non-resonance and the remark after
Proposition~\ref{prop:global_expansion}, $\gamma_q$ carries no logarithm in
$V_\varphi$, so $\sigma_q$ is at most a simple pole of $Z^-_\varphi$, and after a
cut-off near $E$ the part of the integrand supported away from $E$ does not
contribute to its residue. Non-resonance also excludes the candidates $2+2k$
of the strict transform, which meets $E$; hence $\sigma_q\notin\Z$ and
$\tau^0_q\notin\Z$.

The map $z=(c_{v_1}/c_{v_0})\alpha^L$ extends to an $L$-fold branched
covering $E\to\mathbb P^1$ sending $p_-$, $p_+$ and the $L$ points of $E$ on
the strict transform (the zeros of $U(\cdot,0)=c_{v_0}(1+z)$) to $0$,
$\infty$ and $-1$. A partition of unity $\chi_0+\chi_{-1}+\chi_\infty+\chi_1=1$
on $\mathbb P^1$, with $\chi_0,\chi_{-1},\chi_\infty$ supported near
$0,-1,\infty$ and $\chi_1$ vanishing there, pulled back to $E$ by $z$ and
then to a neighbourhood of $E$ by the retractions $(\alpha,\beta)\mapsto\alpha$
and $(\tilde u,v)\mapsto\tilde u$ (which agree, as $\alpha=\tilde u^{-1}$),
splits the localized integral into pieces of the form of
Lemma~\ref{lem:finite_part}(b), with $n$ the normal coordinate
and $m$ a coordinate along $E$: near $p_-$, $(m,n)=(\alpha,\beta)$ and
$\mu(\sigma)=a_--\nu_-\sigma$; near $p_+$, $(m,n)=(\tilde u,v)$ and
$\mu(\sigma)=a_+-\nu_+\sigma$; near a point $\alpha_l$ of $E$ on the strict
transform, $n=\beta$, $m=\alpha-\alpha_l(\beta)$, where $\alpha_l(\beta)$ is
the simple zero of $U(\cdot,\beta)$ near $\alpha_l$, and $\mu(\sigma)=-\sigma$;
elsewhere $(m,n)=(\alpha,\beta)$ and $\mu=0$.
In each case $K_\sigma$ is $\varphi(0)$ times a nowhere vanishing smooth
function raised to the power $-2\sigma$ times a cut-off, and
$\mu(\sigma_q)\notin-1-\Z_{\ge0}$: near $p_\pm$ by non-resonance at $E_{w_\pm}$
if it is a component of the total transform (a candidate of $E_{w_\pm}$
means $a_\pm+1-\nu_\pm \sigma_q\in-\Z_{\ge0}$), and because $\mu=a_\pm\ge0$
otherwise; near the strict transform because $\sigma_q\notin\Z$. By
Lemma~\ref{lem:finite_part}(b), the residue at $\sigma_q$ of each piece is
$-\frac{\pi}{\nu}\,\partial_n^q\partial_{\bar n}^qT(\sigma_q,0)/(q!)^2$, where
$T(\sigma,n)$ is the continued integral over the fibre at $n$, which does
not depend on the coordinate chosen along it.

\emph{The densities along $E$.} For $\operatorname{Re}\sigma$ sufficiently
negative the fibre integrals converge absolutely together with their
derivatives in the normal coordinate, which may be computed under the
integral sign. In the chart $(\alpha,\beta)$ this gives, for the pieces in
that chart with cut-off $\chi$,
\[
\frac{\partial_\beta^q\partial_{\bar\beta}^qT(\sigma,0)}{(q!)^2}=\varphi(0)\int_E\omega_{q,\sigma}\,\chi\,d\Vol(\alpha),\qquad
\omega_{q,\sigma}(\alpha):=\rho_q(\sigma)\,|\alpha|^{2(a_--\nu_-\sigma+\delta_-)}\,|c_{v_0}+c_{v_1}\alpha^L|^{-2\sigma-2q},
\]
with $\rho_0=1$ and $\rho_1(\sigma)=\sigma^2|c'|^2$. For $q=0$ this is the
restriction to $\beta=0$; for $q=1$ it follows from
$\partial_\beta\partial_{\bar\beta}|U|^{-2\sigma}=\sigma^2|U|^{-2\sigma-2}|\partial_\beta U|^2$,
valid because $U$ is holomorphic, and from
$\partial_\beta U(\alpha,0)=c'\alpha^{\delta_-}$. In the chart
$(\tilde u,v)$, the substitution $\alpha=\tilde u^{-1}$,
$\beta=\tilde u^{\mathfrak e}v$, with $d\Vol(\alpha)=|\tilde u|^{-4}d\Vol(\tilde u)$ and
$\partial_v=\tilde u^{\mathfrak e}\partial_\beta$, gives the same formula with
$\omega_{q,\sigma}\,d\Vol(\alpha)$ multiplied by
$|\tilde u|^{2{\mathfrak e}(a+1+q-\nu\sigma)}$; written in $\tilde u$, the integrand is
$|\tilde u|^{2(a_+-\nu_+\sigma+\delta_+)}$ times a smooth function. Both sides
of these identities are meromorphic in $\sigma$, so they persist at
$\sigma=\sigma_q$, where the factor $|\tilde u|^{2{\mathfrak e}(a+1+q-\nu\sigma)}$ equals $1$.
The regularized local integrals are holomorphic at $\sigma_q$; hence, once
Lemma~\ref{lem:finite_part}(b) has extracted the simple pole, this factor is
evaluated at $\sigma_q$, where it equals $1$, and no derivative with respect to
$\sigma$ contributes to the residue.
By Lemma~\ref{lem:finite_part}(a), the value at $\sigma_q$ is the finite part, in
the coordinate $m$ of the piece, of $\varphi(0)\,\omega_{q,\sigma_q}\chi$. Hence
\[
\operatorname{Res}_{\sigma_q}Z^-_\varphi=-\frac{\pi}{\nu}\,\varphi(0)\,\mathcal I_q,
\]
where $\mathcal I_q$ is the sum of these finite parts over the pieces, a
regularization of $\int_E\omega_{q,\sigma_q}\,d\Vol$.

\emph{Evaluation.} Substituting $z=(c_{v_1}/c_{v_0})\alpha^L$, with
$z^*d\Vol(z)=L^2|c_{v_1}/c_{v_0}|^2|\alpha|^{2L-2}d\Vol(\alpha)$, one finds,
for every $\sigma$,
\begin{equation}\label{eq:omega_z}
\omega_{q,\sigma}\,d\Vol(\alpha)=\frac{\rho_q(\sigma)}{L^2}\,|c_{v_0}|^{-2\sigma-2q}\Bigl|\frac{c_{v_0}}{c_{v_1}}\Bigr|^{2\tau^-_q(\sigma)}
z^*\Omega_{\tau^-_q(\sigma),\tau^0_q(\sigma)},
\end{equation}
where $\Omega_{\alpha',\beta'}:=|z|^{2\alpha'-2}|1+z|^{2\beta'-2}\,d\Vol(z)$
and $\tau^-_q(\sigma)$, $\tau^0_q(\sigma)$ are given by
\eqref{eq:taus} with $\sigma$ in place of $\sigma_q$. For $(\alpha',\beta')\in\C^2$
consider the four integrals $\int_\C\chi\,\Omega_{\alpha',\beta'}$,
$\chi\in\{\chi_0,\chi_{-1},\chi_\infty,\chi_1\}$. In the coordinates $z$,
$z+1$ and $1/z$ near $0$, $-1$ and $\infty$, the density
$\Omega_{\alpha',\beta'}$ is $|z|^{2\alpha'-2}$, $|1+z|^{2\beta'-2}$ and
$|1/z|^{2(1-\alpha'-\beta')-2}$ times a smooth function, so by
Lemma~\ref{lem:finite_part}(a) the four integrals extend holomorphically to
the complement $\Lambda^*$ of
$\{\alpha'\in-\Z_{\ge0}\}\cup\{\beta'\in-\Z_{\ge0}\}\cup\{1-\alpha'-\beta'\in-\Z_{\ge0}\}$,
which is connected. Their sum equals \eqref{eq:beta} on its domain of
convergence, hence $\pi\mathrm G(\alpha')\mathrm G(\beta')\mathrm G(1-\alpha'-\beta')$
on $\Lambda^*$. Likewise, for each piece, $\int_E(\chi\circ z)\,z^*\Omega_{\alpha',\beta'}$,
written in the coordinate $m$ of the piece, extends holomorphically off a
locally finite union of hyperplanes and equals
$L\int_\C\chi\,\Omega_{\alpha',\beta'}$ where both converge, hence wherever
both are holomorphic. At $(\alpha',\beta')=(\tau^-_q,\tau^0_q)$ the
exponents in the coordinates $m$ are $L\tau^-_q-1=a_--\nu_-\sigma_q+\delta_-$
near $p_-$, $L\tau^+_q-1=a_+-\nu_+\sigma_q+\delta_+$ near $p_+$ and
$\tau^0_q-1=-\sigma_q-q$ near the strict transform; since $\delta_\pm\ge0$, the
argument above shows that none of them lies in $-1-\Z_{\ge0}$. In particular
$\tau^\pm_q\notin-\Z_{\ge0}$, so the point lies in $\Lambda^*$ and off the
exceptional sets of the pieces. By Lemma~\ref{lem:finite_part}(a) and
\eqref{eq:omega_z}, each finite part in $\mathcal I_q$ is the value at that
point of the corresponding continued integral, multiplied by the constant in
\eqref{eq:omega_z}. Summing over the pieces,
\[
\mathcal I_q=\rho_q(\sigma_q)\,\frac{\pi}{L}\,|c_{v_0}|^{-2\sigma_q-2q}
\Bigl|\frac{c_{v_0}}{c_{v_1}}\Bigr|^{2\tau^-_q}\mathrm G(\tau^-_q)\,\mathrm G(\tau^0_q)\,\mathrm G(\tau^+_q).
\]
By \eqref{eq:res_to_coef}, the coefficient of $\eps^{\gamma_q}$ in
$V_\varphi$ is $\pi\varphi(0)\mathcal I_q/(\nu \sigma_q)$, and $\nu \sigma_q=a+1+q$.

\emph{From $V_\varphi$ to $V_B$.} Let $B$ be admissible and choose
$\varphi\in C^\infty_c(B)$, $\varphi\ge0$, equal to $1$ near $0$. By
Proposition~\ref{prop:domain_independence}(a), $V_B-V_\varphi$ has an expansion in the pure
powers $\eps^{2k+2}$, and $\gamma_q\notin2\Z$. Hence the coefficient of
$\eps^{\gamma_q}$ in $V_B$ is the one computed with $\varphi(0)=1$. The
criterion for $\gamma_q\in\mathcal S(f;B)$ and the sign follow from the properties of $\mathrm G$, since
$\tau^\pm_q\notin-\Z_{\ge0}$ and $\tau^0_q\notin\Z$.
\end{proof}

The two hypotheses on $\gamma_1$ play different roles. Non-resonance has to
be checked separately, since that of $\gamma_0$ does not imply that of
$\gamma_1$: for $x^2+y^3$ one has $\gamma_0=\frac53$ and $\gamma_1=2$, a
candidate of the strict transform. The single-monomial hypothesis is used
because the normal derivative in the proof produces
$|\partial_\beta U(\alpha,0)|^2$, which with several monomials on that level
is the squared modulus of a sum, and the reduction to one Beta integral no
longer applies; we do not claim that it is necessary for $\gamma_1$ to occur.
If no monomial of $f$ lies on the level $\nu+1$, then
$\partial_\beta U(\alpha,0)=0$, and the same proof shows that, for
non-resonant $\gamma_1$, the coefficient of $\eps^{\gamma_1}$ is zero.

\begin{proposition}
\label{prop:two_edges}
For $f=x^4+x^2y^3+y^7$ and every admissible domain $B$,
\[
V_B(\eps)=A_{5/6}\,\eps^{5/6}+A_{6/7}\,\eps^{6/7}+A_{8/7}\,\eps^{8/7}+O\bigl(\eps^{7/6}\bigr),
\]
with
\begin{align*}
A_{5/6}&=\frac{\pi^2}{5}\,\mathrm G\bigl(\tfrac13\bigr)\mathrm G\bigl(\tfrac7{12}\bigr)\mathrm G\bigl(\tfrac1{12}\bigr)\approx30.569,\\
A_{6/7}&=\frac{\pi^2}{6}\,\mathrm G\bigl(\tfrac47\bigr)\mathrm G\bigl(-\tfrac1{14}\bigr)\approx-18.858,\\
A_{8/7}&=\frac{2\pi^2}{49}\,\mathrm G\bigl(\tfrac52\bigr)\mathrm G\bigl(-\tfrac47\bigr)\mathrm G\bigl(-\tfrac{13}{14}\bigr)\approx13.760 .
\end{align*}
In particular $\mathcal S(f;B)\cap(0,\frac76)=\{\frac56,\frac67,\frac87\}$, the
second coefficient is negative, and the shifted candidate $\frac87$ occurs.
\end{proposition}

\begin{proof}
The Newton polygon of $f$ has vertices $(4,0)$, $(2,3)$,
$(0,7)$ and the two compact edges $[(4,0),(2,3)]$ and
$[(2,3),(0,7)]$, with primitive inward normals $(3,2)$ and $(2,1)$
and lattice lengths $1$ and $2$. The face polynomials $x^2(x^2+y^3)$ and
$y^3(x^2+y^4)$ have no critical points on $(\C^*)^2$, so $f$ is Newton
non-degenerate; it has $1+2=3$ branches. A regular fan refining the dual fan
has the rays $(1,0)$, $(2,1)$, $(3,2)$, $(1,1)$, $(0,1)$; the exceptional
components are those of the three interior rays. The rays $(1,0)$ and
$(0,1)$ have $\nu=0$ (the monomials $y^7$ and $x^4$), so their divisors are
not in the total transform. The resolution data are
\[
\begin{array}{c|ccccc}
D & \nu_D & a_D & \gamma_D & d_D & s_D\\\hline
E_{(2,1)} & 7 & 2 & \frac67 & 1 & 2\\
E_{(3,2)} & 12 & 4 & \frac56 & 2 & 1\\
E_{(1,1)} & 4 & 1 & 1 & 1 & 0\\
\widetilde C_j & 1 & 0 & 2 & &
\end{array}
\]
The dual graph is the chain $E_{(2,1)}-E_{(3,2)}-E_{(1,1)}$, with two
branches on $E_{(2,1)}$ and one on $E_{(3,2)}$. By \eqref{eq:zeta_ds},
$\Delta_1(t)=(1-t)(1-t^7)(1+t^4+t^8)$.

\emph{Candidates.} $\cG_\pi\cap(0,\frac76)=\{\frac56,\frac67,1,\frac87\}$,
coming from $E_{(3,2)}$ ($\frac56$, and $1$ with $k=1$), $E_{(2,1)}$
($\frac67$, and the shifted candidate $\frac87$ with $k=1$) and
$E_{(1,1)}$ ($1$); the next candidate is $\frac76$, from $E_{(3,2)}$ alone.
The exponent $1$ is resonant at the crossing $E_{(3,2)}\cap E_{(1,1)}$, so
Proposition~\ref{prop:global_expansion} does not exclude a term $\eps\Le$.

\emph{The monodromy test excludes the exponent $1$.} For $\gamma=1$ the
root of unity $e^{i\pi}=-1$ has order $n=2$; the components with
$2\mid\nu_i$ are $E_{(3,2)}$ and $E_{(1,1)}$, so by
Proposition~\ref{thm:test}(b),
$m_2=(2+1-2)+(1+0-2)=0$; equivalently $\Delta_1(-1)\ne0$. Hence
$1\notin\mathcal S(f;B)$. The other three exponents pass the test, with
$m_{12}=m_7=1$.

\emph{Theorem~\ref{thm:binomial} decides the other three.} All coefficients
of $f$ are $1$, and the data entering \eqref{eq:taus} are:
\[
\begin{array}{c|c|c|c|c|c|c}
E & v_0\to v_1 & L & w_-\ (\nu_-,a_-+1) & w_+\ (\nu_+,a_++1) & q & (\tau^-_q,\tau^0_q,\tau^+_q)\\\hline
E_{(3,2)} & (4,0)\to(2,3) & 1 & (1,1)\ (4,2) & (2,1)\ (7,3) & 0 & (\frac13,\frac7{12},\frac1{12})\\
E_{(2,1)} & (0,7)\to(2,3) & 2 & (1,0)\ (0,1) & (3,2)\ (12,5) & 0 & (\frac12,\frac47,-\frac1{14})\\
E_{(2,1)} & (0,7)\to(2,3) & 2 & (1,0)\ (0,1) & (3,2)\ (12,5) & 1 & (\frac52,-\frac47,-\frac{13}{14})
\end{array}
\]
For $q=1$ the unique point at level $\nu+1=8$ is $v'=(4,0)$, with
$\delta_-=4$ and $\delta_+=0$. The three exponents are non-resonant:
$7\cdot\frac5{12}$, $4\cdot\frac5{12}$, $12\sigma_q$ and $4\sigma_q$ ($q=0,1$) are
not integers, and $\sigma_q\notin\Z$ excludes the strict transforms. No $\tau^\pm_q$ is a positive integer.

\emph{Conclusion.} There are no other terms below $\frac76$, and the next
candidate, $\frac76$, comes from $E_{(3,2)}$ alone and carries no logarithm.
The prefactors of Theorem~\ref{thm:binomial} are $\frac{\pi^2}{1\cdot5}$,
$\frac{\pi^2}{2\cdot3}$ (with $\mathrm G(\frac12)=1$) and
$\frac{\pi^2(4/7)^2}{2\cdot4}=\frac{2\pi^2}{49}$. The signs follow from the
sign of $\sin(\pi z)$: only $\mathrm G(-\frac1{14})$, $\mathrm G(-\frac47)$ and
$\mathrm G(-\frac{13}{14})$ are negative.
\end{proof}

The naive integral along $E_{(2,1)}$ that gives $A_{6/7}$ diverges at
$p_+=E_{(2,1)}\cap E_{(3,2)}$, and its regularization is negative. Unlike
Example~\ref{ex:cusp}, $\mathcal S(f;B)$ has non-integer exponents other than
$2\lct_0(f)$.

\begin{example}[A shifted candidate that does not occur]
\label{ex:vanishing}
Let $f=y^7+x^2y^3+x^3y^2+x^5$. The compact edges of its Newton polygon are
$[(0,7),(2,3)]$ and $[(2,3),(5,0)]$, with primitive inward normals $(2,1)$
and $(1,1)$. The face polynomials are $y^3(y^4+x^2)$ and
$x^2(y^3+xy^2+x^3)$, and $y^3+y^2+1$ has discriminant $-31$, so $f$ is Newton
non-degenerate. The fan with rays $(1,0)$, $(2,1)$, $(1,1)$, $(0,1)$ is
regular. Its exceptional components are $E_{(2,1)}$, with $(\nu,a)=(7,2)$ and
$(d,s)=(1,2)$, and $E_{(1,1)}$, with $(\nu,a)=(5,1)$ and $(d,s)=(1,3)$, and
$\Delta_1(t)=(1-t)(1-t^7)(1-t^5)^2$ by \eqref{eq:zeta_ds}.

The exponent $\frac87$ is the first shifted candidate of the rupture component
$E_{(2,1)}$. It passes the monodromy test, since $e^{8\pi i/7}$ has order $7$
and $m_7=1$. The edge $[(0,7),(2,3)]$ is binomial, $x^3y^2$ is the only
monomial on the level $2i+j=8$, and $\frac87$ is non-resonant, because
$5\cdot\frac47$ and $\frac47$ are not integers. With $v_0=(0,7)$,
$v_1=(2,3)$, $w_-=(1,0)$ and $w_+=(1,1)$ we have $L=2$, $\delta_-=3$ and
$\delta_+=0$, and \eqref{eq:taus} gives
\[
(\tau^-_1,\tau^0_1,\tau^+_1)=\bigl(2,-\tfrac47,-\tfrac37\bigr).
\]
Since $\tau^-_1$ is a positive integer, $\frac87\notin\mathcal S(f;B)$ for
every admissible domain $B$, by Theorem~\ref{thm:binomial}.

The same exponent gives a pole for another weight. Let
$\varphi\in C^\infty_c(B)$ be nonnegative and equal to $|y|^2$ near $0$. In the
chart $x=\alpha\beta^2$, $y=\beta$ we have $f\circ\pi=\beta^7U$ with
$U(\alpha,0)=1+\alpha^2$, $|\Jac\pi|^2=|\beta|^4$ and
$\varphi\circ\pi=|\beta|^2$ near $E_{(2,1)}$, and the computation in the proof
of Theorem~\ref{thm:binomial} gives
\[
\operatorname{Res}_{4/7}Z^-_\varphi=-\frac{\pi}{7}\int_{\C}|1+\alpha^2|^{-8/7}\,d\Vol(\alpha)\neq0 ,
\]
where the integral converges. This is the situation described in
Remark~\ref{rem:literature}.
\end{example}

\section{Conclusion}
\label{sec:conclusion}

A resolution of the curve gives the candidate exponents of the volume, the
monodromy excludes some of them, and the coefficients decide which of the
others occur. The logarithmic coefficients are sums of squared moduli
(Proposition~\ref{prop:global_expansion}); at the leading exponent they
detect whether two components compute the log canonical threshold
(Theorem~\ref{thm:leading}), and in general they are not invariants of right
equivalence (Proposition~\ref{prop:node_unit}). For a binomial edge of the
Newton polygon, Theorem~\ref{thm:binomial} gives the coefficients of the
exponent of the edge and of its first shifted candidate, when these are
non-resonant, as products of three values of $\mathrm G$. With this formula,
the volume of $x^4+x^2y^3+y^7$ has a negative subdominant coefficient and a
shifted candidate that occurs, while for $y^7+x^2y^3+x^3y^2+x^5$ a shifted
candidate allowed by the monodromy does not occur.

\section*{Acknowledgements}
We thank Guillem Blanco for his careful reading of an earlier manuscript,
and in particular for pointing out the shifted candidates coming from
non-constant units, which led to the residue computations of
Section~\ref{sec:binomial}. The second author acknowledges
the support of FAPESP, Brazil, grant no.~2025/27952-9, and CAPES, Brazil,
through the MATH-AmSud program, grant no.~88881.179491/2025-01.

\end{document}